\documentclass[11pt,a4paper]{article}
\usepackage[margin=24mm]{geometry}
\usepackage[english]{babel}
\usepackage{amsmath,amssymb,amsthm,mathrsfs}
\usepackage[title]{appendix}
\usepackage[numbers,sort&compress]{natbib}
\usepackage[hidelinks]{hyperref}
\hypersetup{pdfauthor={Yujian Zheng},pdftitle={Inverse problem for a parabolic equation on admissible manifolds from partial lateral boundary and final-time data}}
\allowdisplaybreaks[2]
\newtheorem{theorem}{Theorem}[section]
\newtheorem{lemma}[theorem]{Lemma}
\newtheorem{proposition}[theorem]{Proposition}

\theoremstyle{definition}
\newtheorem{definition}[theorem]{Definition}
\theoremstyle{remark}

\title{Inverse problem for a parabolic equation on admissible manifolds from partial lateral boundary and final-time data}
\author{Yujian Zheng\thanks{School of Mathematics and Statistics, Huazhong University of Science and Technology, Wuhan, China.
Email: \href{mailto:d202280014@hust.edu.cn}{d202280014@hust.edu.cn}.
ORCID: \url{https://orcid.org/0009-0003-2889-9193}.}}
\date{}
\begin{document}
\maketitle
\begin{abstract}
We study an inverse problem for a parabolic equation with a
time-dependent potential on a compact product-admissible Riemannian
manifold with boundary. The input consists of an initial value and
Dirichlet data supported on one part of the lateral boundary, while
the observations consist of the final-time value and the Neumann trace
on another part of the lateral boundary. Assuming that the two
potentials agree on the lateral boundary and that the tangential part
of the boundary has zero measure, we prove global uniqueness for
continuous time-dependent potentials. The proof is based on Carleman
estimates with boundary terms for the forward and adjoint parabolic
operators. These estimates yield solvability results by duality and
allow us to construct complex geometrical optics solutions with
prescribed partial boundary behavior. A Green-type integral identity
then reduces the inverse problem to the injectivity of an attenuated
geodesic ray transform on the transversal simple manifold. We also
explain how the result extends to general admissible metrics for the
conformally normalized parabolic operator.
\end{abstract}
\begin{quote}\small
\end{quote}
\section{Introduction and statements of results}\label{sec1}

Let \((M,g)\) be a smooth, compact, oriented Riemannian manifold of
dimension \(n\geq 3\) with smooth boundary \(\partial M\). We write
\begin{align*}
    Q=(0,T)\times M,\qquad \Sigma=(0,T)\times \partial M,
\end{align*}
where \(0<T<\infty\). The Laplace--Beltrami operator associated with the
metric \(g\) is denoted by \(\Delta_g\). In local coordinates,
\(\Delta_g = |g|^{-1/2}\partial_{x_j} \bigl(|g|^{1/2}g^{jk}\partial_{x_k}\bigr),\)
where \((g^{jk})\) is the inverse of \((g_{jk})\) and \(|g|=\det(g_{jk})\).
We use Einstein's summation convention throughout the paper.

For \(q\in L^\infty(Q)\), we use the notation
\begin{align*}
    \mathcal L_{g,q}:=\partial_t-\Delta_g+q,
    \qquad
    \mathcal L^*_{g,q}:=-\partial_t-\Delta_g+\overline q
\end{align*}
for the parabolic operator with potential \(q\) and its formal adjoint,
respectively.

Consider the initial boundary value problem, abbreviated to IBVP in the sequel,
\begin{equation}\label{1.1}
\left\{
\begin{aligned}
\mathcal L_{g,q}u &=0 
&&(t,x)\in Q,\\
u(t,x)&=f(t,x) 
&&(t,x)\in \Sigma,\\
u(0,x)&=u_0(x)
&&x\in M.
\end{aligned}
\right.
\end{equation}

The main goal of the present paper is to determine the time-dependent coefficient \(q\) from an input-output map in which the initial value and Dirichlet data supported on one part of the lateral boundary are used as inputs, while the final-time value and the Neumann trace on another part of the lateral boundary are observed. This problem arises naturally in various physical contexts involving diffusion processes, such as heat conduction, mass transfer and contaminant transport.

We first introduce the geometric and functional-analytic settings in order to define the input-output map associated to the IBVP \eqref{1.1} and state the main theorem of this paper.

\begin{definition}[Admissible and product-admissible manifolds]
\label{def:admissible}
Let $(M,g)$ be a compact, oriented Riemannian manifold of dimension
$n\geq 3$ with smooth boundary. We call $(M,g)$ \emph{admissible} if
there exist a compact simple $(n-1)$-dimensional Riemannian manifold
$(M_0,g_0)$ with boundary and a smooth positive function
\(c\in C^\infty(\mathbb{R}\times M_0),\)
such that $(M,g)$ is isometrically embedded in
\(\bigl(\mathbb{R}\times \operatorname{int}(M_0), c(x)(\mathrm{d}x_1^2\oplus g_0)\bigr).\)
Here, simplicity of \((M_0,g_0)\) means that \(\partial M_0\) is
strictly convex and that, for every \(x\in M_0\), the exponential map
\(\exp_x\) is a diffeomorphism from its maximal domain in \(T_xM_0\)
onto \(M_0\).

If the conformal factor can be chosen to be $c\equiv 1$, so that
\(g=\mathrm{d}x_1^2\oplus g_0\)
on $M$, we call $(M,g)$ \emph{product-admissible}. Thus,
product-admissible manifolds form the special subclass $c\equiv1$ of
admissible manifolds.
\end{definition}

Examples of admissible manifolds include compact submanifolds of Euclidean spaces, of spheres with one point removed, and of hyperbolic spaces. As shown in \cite{FerreriaKenigSalo2009}, the assumptions for admissible manifolds are applied in various contexts, such as selecting a limiting Carleman weight, calculating Carleman estimates, proving the injectivity of the geodesic ray transform, and in many other places. 

In the present paper, in order to avoid unnecessarily lengthy notation and
technical complications in the proofs, we mainly consider the product-admissible case. The corresponding result for a general admissible manifold with \(c\not\equiv 1\), formulated for the conformally normalized parabolic operator \(c^{-1}\partial_t-\Delta_g+q\), will be stated and discussed in the appendix. If we write \(x\in M\) as \(x:=(x_1,x')\in \mathbb{R}\times M_0\), then the limiting Carleman weight \(\varphi(x):=x_1\) gives us a canonical way to decompose \(\partial M\) into the three parts given by
\begin{align*}
    \partial M_\pm:=\{x\in \partial M;\enspace\pm\partial_\nu\varphi>0\},\qquad \partial M_{\mathrm{tan}}:=\{x\in \partial M;\enspace\partial_\nu\varphi=0\},
\end{align*}
where \(\nu(x)\) is the outward unit normal vector to \(\partial M\) with respect to the metric \(g\). We define \(\Sigma_\pm=(0,T)\times\partial M_\pm\) and \(\Sigma_{\mathrm{tan}}=(0,T)\times \partial M_{\mathrm{tan}}\). It is obvious that \(\Sigma=\Sigma_-\cup\Sigma_{\mathrm{tan}}\cup\Sigma_+\).

Following Lions and Magenes \cite{LionsMagenes1972}, for \(r,s\geq0\), we set
\(H^{r,s}(\Sigma) :=L^2(0,T;H^r(\partial M)) \cap H^s(0,T;L^2(\partial M)).\)
For \(r,s>0\), let \(H^{r,s}_0(\Sigma)\) be the closure of
\(C^\infty_0(\Sigma)\) in \(H^{r,s}(\Sigma)\), and define
\(H^{-r,-s}(\Sigma):=\bigl(H^{r,s}_0(\Sigma)\bigr)'.\)
Since the temporal regularity exponent \(1/4\) is below the trace
threshold \(1/2\), one has
\(H^{1/2,1/4}_0(\Sigma)=H^{1/2,1/4}(\Sigma).\)
Consequently,
\(H^{-1/2,-1/4}(\Sigma) =\bigl(H^{1/2,1/4}(\Sigma)\bigr)'.\)
We refer to \cite[Appendix A]{ChoulliKian2018} for the corresponding
anisotropic Sobolev-space facts.
We also write
\(H^{-1}(M):=\bigl(H^1_0(M)\bigr)'.\)
As we show in Section \ref{sec2}, for \(q\in L^\infty(Q)\), \(f\in H^{-\frac{1}{2},-\frac{1}{4}}(\Sigma)\) and \(u_0(x)\in H^{-1}(M)\), the IBVP \eqref{1.1} admits a unique transposition solution \(u\in L^2(Q)\). Additionally, define
\begin{align*}
    \mathcal{D}_+
    =\{f\in H^{-\frac12,-\frac14}(\Sigma);
    \enspace f|_{\Sigma_-}=0\}
\end{align*}
and equip \(\mathcal D_+\) with the norm inherited from \(H^{-1/2,-1/4}(\Sigma)\). We also define \(H^{-3/2,-3/4}(\Sigma_-)\) as the quotient space
\[
 H^{-3/2,-3/4}(\Sigma_-)
 :=
 \left\{h|_{\Sigma_-}:
 h\in H^{-3/2,-3/4}(\Sigma)\right\},
\]
equipped with its natural quotient norm. Then the partial input-output map
\begin{align*}
    \Lambda^{\Sigma_+,\Sigma_-}_q:H^{-1}(M)\times\mathcal{D}_+&\to H^{-1}(M)\times H^{-\frac{3}{2},-\frac{3}{4}}(\Sigma_-)\\
    (u_0,f)&\longmapsto\bigl(r_Tu,\tau_1u|_{\Sigma_-}\bigr)
\end{align*}
is well-defined and bounded.

The main result of this paper is the following uniqueness theorem.

\begin{theorem}\label{T1.2}
    Let \((M,g)\) be a product-admissible manifold of dimension \(n\geq3\), and let \(q_j\in C(\overline{Q})\), \(j=1,2\). If \(\partial M_\mathrm{tan}\) has zero measure in \(\partial M\) and \(q_1=q_2\) on \(\Sigma\), then \(\Lambda^{\Sigma_+,\Sigma_-}_{q_1}=\Lambda^{\Sigma_+,\Sigma_-}_{q_2}\) implies that \(q_1=q_2\) in \(Q\). 
\end{theorem}

We briefly describe the main ideas of the proof. We first establish Carleman estimates with boundary terms for the forward and adjoint operators, and use the resulting solvability statements to construct complex geometrical optics solutions with the required boundary behavior. The equality of the partial input-output maps then yields a Green-type integral identity involving \(q_1-q_2\). Finally, substitution of the complex geometric optics solutions and passage to the semiclassical limit reduce the uniqueness problem to the injectivity of an attenuated geodesic ray transform on the transversal simple manifold, which has already been proved in \cite{FerreriaKenigSalo2009}.

The inverse determination of coefficients in parabolic equations from boundary measurements has a long history. For time-independent potentials, early results in Euclidean domains include \cite{AvdoninSeidman1995,Isakov1991}, building on Calder\'on-type techniques originating in \cite{SylvesterUhlmann1987} and on the boundary control method pioneered by Belishev \cite{Belishev2007}. The recovery of time-dependent coefficients is more delicate because the temporal dependence removes the usual overdetermination and must be treated together with the causal structure of the equation. Choulli and Kian obtained stability first for coefficients separable in time and space \cite{ChoulliKian2013}, and later for general time-dependent potentials from partial Dirichlet-to-Neumann data \cite{ChoulliKian2018}. Fan and Duan subsequently proved uniqueness from partial boundary measurements by constructing complex geometrical optics solutions with a separable weight \cite{FanDuan2021}. Related works address time-dependent first-order perturbations, including recovery from final-time or single measurements \cite{DengYuYang2008,ChengYamamoto2002}, stability for convection--diffusion equations \cite{BellassouedRassas2020}, and uniqueness from partial data \cite{SahooVashisth2020}; nonlinear variants have also been considered \cite{FeizmohammadiKianUhlmann2022}. Most of these results are formulated in Euclidean domains. The manifold setting is less developed; see, for instance, \cite{MishraPurohitVashisth2025} for recovery modulo gauge invariance. The main result of the present work proves uniqueness for a general time-dependent potential on a product-admissible Riemannian manifold from partial lateral boundary measurements together with a final-time observation. The corresponding result for a general admissible metric is obtained in Appendix~\ref{app:conformal} for the conformally normalized operator \(c^{-1}\partial_t-\Delta_g+q\). Our approach is related to geometric inverse problems for elliptic equations \cite{FerreriaKenigSalo2009,Kenigsalo2013,FerreiraKurylevLassasSalo2016} and for dynamical equations \cite{BellassouedFerreira2010,BellassouedKianSoccorsi2018,Eskin2008, KianSoccorsi2019,Ben2015,Eskin2017,Ricardo2013}, while addressing the additional difficulties created by the parabolic time direction and the time dependence of the coefficient.

The remainder of the paper is organized as follows. In Section \ref{sec2}, we
establish the existence and uniqueness of weak solutions to the
initial-boundary value problem and prove the boundedness of the associated
input-output map. Section \ref{sec3} is devoted to Carleman estimates with boundary
terms and the corresponding solvability result. In Section \ref{sec4}, these
estimates are used to construct complex geometrical optics solutions with the
required boundary behavior. Section \ref{sec5} derives the integral identity from the
equality of the partial Cauchy data and completes the proof of uniqueness.
The reduction from a general admissible metric to the product case is
presented in the appendix.

\section{Preliminaries}
\label{sec2}

This section is mainly dedicated to the IBVP \eqref{1.1}. We construct the necessary framework leading to the rigorous definition of the input-output map. 

We begin by introducing some notation for geometry and function spaces employed throughout this section and the subsequent sections. Let $(M,g)$ be some Riemannian manifold of
dimension \(n\geq 3\) with boundary. By \(dV_g\) we denote the volume form on \((M,g)\), and by \(dS_g\) the induced volume form on \(\partial M\). By \(\nabla\cdot=g^{jk}\frac{\partial\cdot}{\partial_{x_j}}\partial_{x_k}\) we denote the gradient operator on \((M,g)\) and by $\langle\cdot,\cdot\rangle_g$ and \(\lvert\cdot\rvert_g \) the inner product and the norm of vectors in \((M,g)\). For a complex Hilbert space \(H\) with conjugate dual \(H'\), we denote the duality pairing by \((F,u)_{H',H}\), where \(F\in H'\) and \(u\in H\). All inner products and duality pairings are conjugate-linear in the first argument and linear in the second. When \(H\) is identified with \(H'\) through the Riesz isomorphism, we simply write \((u,v)_H\), where \(u,v\in H\).

We define 
\(\mathcal{H}_\pm=\{u\in L^2(Q);\enspace (\pm\partial_t-\Delta_g)u\in L^2(Q)\}\)
equipped with the norm
\(\lVert u\rVert_{\mathcal{H}_\pm}=\lVert u\rVert_{L^2(Q)}+\lVert (\pm\partial_t-\Delta_g)u\rVert_{L^2(Q)}.\)
Proceeding similarly to \cite[Theorem 4]{Kian2016}, we show that \(C^\infty(\overline{Q})\) is dense in \(\mathcal{H}_\pm\). With this property, one may extend the following trace maps to the functional spaces we desire.
\begin{proposition}\label{P2.1}
    The maps
    \(\tau_0 u=u|_\Sigma,\quad \tau_1 u=\partial_\nu u|_\Sigma,\quad r_0u=u(0,x),\quad r_Tu=u(T,x)\)
    initially defined for \(u\in C^\infty(\overline{Q})\), are extended to bounded operators
    \begin{align*}
        \tau_0:\mathcal{H}_\pm\to H^{-\frac{1}{2},-\frac{1}{4}}(\Sigma),\quad \tau_1:\mathcal{H}_\pm\to H^{-\frac{3}{2},-\frac{3}{4}}(\Sigma),\quad r_0,r_T:\mathcal{H}_\pm\to H^{-1}(M). 
    \end{align*}
\end{proposition}
\begin{proof}
    We give the proof for \(\mathcal{H}_+\). The proof for \(\mathcal{H}_-\) is identical with the time direction reversed. Denote 
    \begin{align*}
        P_+=\partial_t-\Delta_g,\qquad P_-=-\partial_t-\Delta_g.
    \end{align*}
    For \(u,W\in C^\infty(\overline{Q})\), Green's identity gives 
    \begin{align}\label{2.1}
        \int_Q \overline{P_+u}\,W\,dV_gdt-\int_Q &\overline u\,P_-W\,dV_gdt\notag\\
        &=\int_\Sigma(\overline u\,\partial_\nu W-\overline{\partial_\nu u}\,W)dS_gdt
        +\int_M (\overline u\,W)|^{t=T}_{t=0}dV_g.
    \end{align}
    We first extend the Dirichlet trace. Let \(\eta\in H^{\frac{1}{2},\frac{1}{4}}(\Sigma)\). By the standard parabolic trace-extension theorem on compact manifolds with boundary (see for example, \cite[section 2.5]{LionsMagenes1972}), there exists \(W\in H^{2,1}(Q)\) such that
    \(W|_\Sigma=0,\quad \partial_\nu W|_\Sigma=\eta,\quad W|_{t=0}=W|_{t=T}=0,\)
    and
    \begin{align}\label{2.2}
        \lVert W\rVert_{H^{2,1}(Q)}\leq C\lVert \eta\rVert_{H^{\frac{1}{2},\frac{1}{4}}(\Sigma)}.
    \end{align}
    Following the same procedure in \cite[Appendix A]{ChoulliKian2018}, we may prove that \((H^{\frac{1}{2},\frac{1}{4}}(\Sigma))'=H^{-\frac{1}{2},-\frac{1}{4}}(\Sigma)\). Then for \(u\in C^\infty(\overline{Q})\), \eqref{2.1} gives 
    \begin{align*}
        (\tau_0u,\eta)_{H^{-\frac{1}{2},-\frac{1}{4}}(\Sigma),\,H^{\frac{1}{2},\frac{1}{4}}(\Sigma)}
        =\int_Q \overline{P_+u}\,W\,dV_gdt-\int_Q \overline u\,P_-W\,dV_gdt.
    \end{align*}
    Therefore
    \begin{align}\label{2.3}
        \lvert(\tau_0u,\eta)_{H^{-\frac{1}{2},-\frac{1}{4}}(\Sigma),\,H^{\frac{1}{2},\frac{1}{4}}(\Sigma)}\rvert&\leq\lVert P_+u\rVert_{L^2(Q)}\lVert W\rVert_{L^2(Q)}+\lVert u\rVert_{L^2(Q)}\lVert P_-W\rVert_{L^2(Q)}\notag\\
        &\leq C\lVert u\rVert_{\mathcal{H}_+}\lVert \eta\rVert_{H^{\frac{1}{2},\frac{1}{4}}(\Sigma)}
    \end{align}
    Thus \(\tau_0\) can be extended by density to a bounded operator from \(\mathcal{H}_+\) to \(H^{-\frac{1}{2},-\frac{1}{4}}(\Sigma)\).

    Next we extend the Neumann trace. Similarly, let \(\zeta\in H_0^{\frac{3}{2},\frac{3}{4}}(\Sigma)\). Choose \(W\in H^{2,1}(Q)\) such that
    \(W|_\Sigma=\zeta,\quad \partial_\nu W|_\Sigma=0,\quad W|_{t=0}=W|_{t=T}=0,\)
    and
    \begin{align}\label{2.4}
        \lVert W\rVert_{H^{2,1}(Q)}\leq C\lVert \zeta\rVert_{H^{\frac{3}{2},\frac{3}{4}}(\Sigma)}.
    \end{align}
    Then for \(u\in C^\infty(\overline{Q})\), \eqref{2.1} yields
    \begin{align*}
        -(\tau_1u,\zeta)_{H^{-\frac{3}{2},-\frac{3}{4}}(\Sigma),\,H_0^{\frac{3}{2},\frac{3}{4}}(\Sigma)}
        =\int_Q \overline{P_+u}\,W\,dV_gdt-\int_Q \overline u\,P_-W\,dV_gdt.
    \end{align*}
    Hence
    \begin{align}\label{2.5}
        \lvert(\tau_1u,\zeta)_{H^{-\frac{3}{2},-\frac{3}{4}}(\Sigma),\,H_0^{\frac{3}{2},\frac{3}{4}}(\Sigma)}\rvert\leq C\lVert u\rVert_{\mathcal H_+}\lVert\zeta\rVert_{H^{\frac{3}{2},\frac{3}{4}}(\Sigma)}.
    \end{align}
    This proves that \(\tau_1\) can be extended by density to a bounded operator from \(\mathcal{H}_+\) to \(H^{-\frac{3}{2},-\frac{3}{4}}(\Sigma)\).

    It remains to extend the temporal traces. We prove the statement for \(r_T\), the argument for \(r_0\) is analogous. Let \(\psi\in H^{1}_0(M)\). Choose \(W\in H^{2,1}(Q)\) such that
    \(W|_\Sigma=0,\quad W|_{t=0}=0,\quad W|_{t=T}=\psi\)
    and
    \begin{align}\label{2.6}
        \lVert W\rVert_{H^{2,1}(Q)}\leq C\lVert \psi\rVert_{H^1_0(M)}.
    \end{align}
    For \(u\in C^\infty(\overline{Q})\), \eqref{2.1} gives
    \begin{align*}
        (r_T u,\psi)_{H^{-1}(M),H^1_0(M)}=&\int_Q \overline{P_+u}\,W\,dV_gdt-\int_Q \overline u\,P_-W\,dV_gdt\\
        &-(\tau_0u,\partial_\nu W)_{H^{-\frac{1}{2},-\frac{1}{4}}(\Sigma),\,H^{\frac{1}{2},\frac{1}{4}}(\Sigma)}.
    \end{align*}
    This identity, \eqref{2.3} and \eqref{2.6} imply
    \begin{align}\label{2.7}
        \lvert (r_T u,\psi)_{H^{-1}(M),H^1_0(M)}\rvert\leq C\lVert u\rVert_{\mathcal{H}_+}\lVert\psi\rVert_{H^1_0(M)}.
    \end{align}
    Consequently, \(r_T\) can be extended by density to a bounded operator from \(\mathcal{H}_+\) to \(H^{-1}(M)\). This completes the proof of this proposition.
\end{proof}

Next we consider the existence of the transposition solutions of the following IBVP.
\begin{proposition}\label{P2.2}
    Let \(q\in L^\infty(Q)\). For every \(F\in L^2(Q)\), \(f\in H^{-\frac{1}{2},-\frac{1}{4}}(\Sigma)\) and \(u_0\in H^{-1}(M)\), there exists a unique \(u\in \mathcal{H}_+\) such that 
    \begin{equation}\label{2.8}
       \left\{
          \begin{aligned}
              \mathcal L_{g,q}u&=F \qquad in\enspace Q,\\
              \tau_0u&=f,\\
              r_0u&=u_0
          \end{aligned}
       \right. 
    \end{equation}
    satisfying
    \begin{align}\label{2.9}
        \lVert u\rVert_{\mathcal{H}_+}\leq C\left(\lVert F\rVert_{L^2(Q)}+\lVert f\rVert_{H^{-\frac{1}{2},-\frac{1}{4}}(\Sigma)}+\lVert u_0\rVert_{H^{-1}(M)}\right).
    \end{align}
    Likewise, for every \(F\in L^2(Q)\),
    \(f\in H^{-\frac{1}{2},-\frac{1}{4}}(\Sigma)\), and
    \(u_T\in H^{-1}(M)\), there exists a unique
    \(u\in\mathcal H_-\) such that
    \[
       \left\{
          \begin{aligned}
              \mathcal L^*_{g,q}u&=F \qquad in\enspace Q,\\
              \tau_0u&=f,\\
              r_Tu&=u_T,
          \end{aligned}
       \right.
    \]
    and
    \[
        \lVert u\rVert_{\mathcal H_-}\leq
        C\left(\lVert F\rVert_{L^2(Q)}
        +\lVert f\rVert_{H^{-\frac{1}{2},-\frac{1}{4}}(\Sigma)}
        +\lVert u_T\rVert_{H^{-1}(M)}\right).
    \]
\end{proposition}
\begin{proof}
    We prove only the forward assertion. The backward assertion follows from
    the same argument with the time direction reversed and with
    \(\mathcal L_{g,q}\) replaced by \(\mathcal L^*_{g,q}\). For each
    \(G\in L^2(Q)\), let \(z_G\in H^{2,1}(Q)\) be the unique solution of the problem
    \begin{equation*}
        \left\{
           \begin{aligned}
               \mathcal L^*_{g,q}z_G&=G \qquad in\enspace Q\\
               z_G|_{\Sigma}&=0\\
               z_G|_{t=T}&=0.
           \end{aligned}
        \right.
    \end{equation*}
    Standard parabolic regularity gives
    \begin{align}\label{2.10}
        \lVert z_G\rVert_{H^{2,1}(Q)}\leq C\lVert G\rVert_{L^2(Q)}.
    \end{align}
    In particular,
    \begin{align*}
        \partial_\nu z_G|_\Sigma\in H^{\frac{1}{2},\frac{1}{4}}(\Sigma),\quad z_G|_{t=0}\in H^1_0(M).
    \end{align*}
    By the lateral and temporal trace theorems, we have
    \begin{align}\label{2.11}
        \|\partial_\nu z_G\|_{H^{\frac{1}{2},\frac{1}{4}}(\Sigma)}+\|z_G|_{t=0}\|_{H^1_0(M)}\leq C\lVert z_G\rVert_{H^{2,1}(Q)}\leq C\|G\|_{L^2(Q)}.
    \end{align}
    Define a linear functional on \(L^2(Q)\) by 
    \begin{align*}
        l(G)=(F,z_G)_{L^2(Q)}-(f,\partial_\nu z_G)_{H^{-\frac{1}{2},-\frac{1}{4}}(\Sigma),\,H^{\frac{1}{2},\frac{1}{4}}(\Sigma)}+(u_0,z_G|_{t=0})_{H^{-1}(M),H^1_0(M)}.
    \end{align*}
    Then \eqref{2.11} gives 
    \begin{align*}
        \lvert l(G)\rvert\leq C\left(\lVert F\rVert_{L^2(Q)}+\lVert f\rVert_{H^{-\frac{1}{2},-\frac{1}{4}}(\Sigma)}+\lVert u_0\rVert_{H^{-1}(M)}\right)\lVert G\rVert_{L^2(Q)}.
    \end{align*}
    By the Riesz representation theorem, there exists a unique \(u\in L^2(Q)\) such that
    \begin{align*}
        (u,G)_{L^2(Q)}=l(G),\qquad G\in L^2(Q).
    \end{align*}
    We first show that \(\mathcal L_{g,q}u=F\). Let \(\xi\in C^\infty_0(Q)\), and take \(G=\mathcal L^*_{g,q}\xi\). We have \(z_G=\xi\). Then calculating \(l(\mathcal L^*_{g,q}\xi)\) gives 
    \((u,\mathcal L^*_{g,q}\xi)_{L^2(Q)}=(F,\xi)_{L^2(Q)}.\)
    This means \(\mathcal L_{g,q}u=F\) in the sense of distributions. Since \(F\in L^2(Q)\), we get \(u\in \mathcal{H}_+\).
    It remains to identify the traces. Let \(z\in H^{2,1}(Q)\) satisfying 
    \(z|_\Sigma=0,\quad z|_{t=T}=0.\)
    Taking \(G=\mathcal L^*_{g,q} z\), we obtain 
    \begin{align*}
        (u,\mathcal L^*_{g,q} z)_{L^2(Q)}&=l(\mathcal L^*_{g,q} z)\\
        &=(F,z)_{L^2(Q)}-(f,\partial_\nu z)_{H^{-\frac{1}{2},-\frac{1}{4}}(\Sigma),\,H^{\frac{1}{2},\frac{1}{4}}(\Sigma)}+(u_0,z|_{t=0})_{H^{-1}(M),H^1_0(M)}.
    \end{align*}
    On the other hand, applying Green's identity to \(u\in \mathcal{H}_+\) and \(z\in H^{2,1}(Q)\), and using \(\mathcal L_{g,q}u=F\), \(z|_\Sigma=0\) and \(z|_{t=T}=0\), we get
    \begin{align*}
        (F,z)_{L^2(Q)}-(u,\mathcal L^*_{g,q}z)_{L^2(Q)}=(\tau_0u,\partial_\nu z)_{H^{-\frac{1}{2},-\frac{1}{4}}(\Sigma),\,H^{\frac{1}{2},\frac{1}{4}}(\Sigma)}-(r_0u,z|_{t=0})_{H^{-1}(M),H^1_0(M)}.
    \end{align*}
    Combining these two identities gives
    \begin{align}\label{2.12}
        (\tau_0u-f,\partial_\nu z)_{H^{-\frac{1}{2},-\frac{1}{4}}(\Sigma),\,H^{\frac{1}{2},\frac{1}{4}}(\Sigma)}-(r_0u-u_0,z|_{t=0})_{H^{-1}(M),H^1_0(M)}=0.
    \end{align}
    By the parabolic trace-extension theorem, for every $\eta\in H^{1/2,1/4}(\Sigma)$ there exists $z_\eta\in H^{2,1}(Q)$ satisfying
    \begin{align*}
        z_\eta|_\Sigma=0,\qquad z_\eta|_{t=T}=0,\qquad  \partial_\nu z_\eta|_\Sigma=\eta,\qquad z_\eta|_{t=0}=0.
    \end{align*}
    Testing $z=z_\eta$ with \eqref{2.12} gives
    \begin{align*}
        (\tau_0u-f,\eta)_{H^{-\frac{1}{2},-\frac{1}{4}}(\Sigma),\,H^{\frac{1}{2},\frac{1}{4}}(\Sigma)}=0.
    \end{align*}
    Since $\eta$ is arbitrary, $\tau_0u=f$. Likewise, for every $\zeta\in H^1_0(M)$, the same extension theorem yields $z_\zeta\in H^{2,1}(Q)$ such that
    \begin{align*}
        z_\zeta|_\Sigma=0,\qquad z_\zeta|_{t=T}=0,\qquad \partial_\nu z_\zeta|_\Sigma=0,\qquad z_\zeta|_{t=0}=\zeta.
    \end{align*}
    Testing $z=z_\zeta$ with \eqref{2.12} yields
    \((r_0u-u_0,\zeta)_{H^{-1}(M),H^1_0(M)}=0,\)
    and therefore $r_0u=u_0$.

    The estimate \eqref{2.9} follows from that
    \begin{align*}
        \lVert u\rVert_{\mathcal{H}_+}=\lVert u\rVert_{L^2(Q)}+\lVert F-qu\rVert_{L^2(Q)}\leq (1+\lVert q\rVert_{L^\infty(Q)})\lVert u\rVert_{L^2(Q)}+\lVert F\rVert_{L^2(Q)}
    \end{align*}
    and 
    \begin{align*}
        \lVert u\rVert_{L^2(Q)}=\lVert l\rVert\leq C\left(\lVert F\rVert_{L^2(Q)}+\lVert f\rVert_{H^{-\frac{1}{2},-\frac{1}{4}}(\Sigma)}+\lVert u_0\rVert_{H^{-1}(M)}\right).
    \end{align*}
    Here \(\lVert l\rVert\) denotes the norm of the operator \(l\).

    Finally, uniqueness follows by duality. If \(u\in \mathcal{H}_+\) satisfies
    \begin{align*}
        \mathcal L_{g,q}u=0,\qquad \tau_0u=0,\qquad r_0u=0,
    \end{align*}
    and for any \(G\in L^2(Q)\), let \(z_G\) solve the problem
    \begin{align*}
        \mathcal L^*_{g,q}z_G=G,\qquad z_G|_\Sigma=0,\qquad z_G|_{t=T}=0.
    \end{align*}
    Green's identity gives 
    \((u,G)_{L^2(Q)}=0.\)
    Since \(G\) is arbitrary, \(u=0\). This completes the proof.
\end{proof}

We end this section by the following proposition.
\begin{proposition}
    The input-output map \(\Lambda_q^{\Sigma_+,\Sigma_-}\) is well-defined and bounded.
\end{proposition}
\begin{proof}
    For each \((u_0,f)\in H^{-1}(M)\times \mathcal{D}_+\), Proposition \ref{P2.2} gives a unique \(u\in \mathcal{H}_+\) satisfying 
    \begin{align*}
        \mathcal L_{g,q}u=0,\qquad r_0u=u_0,\qquad \tau_0u=f.
    \end{align*}
    By Proposition \ref{P2.1}, \(r_Tu\in H^{-1}(M)\) and \(\tau_1u\in H^{-\frac{3}{2},-\frac{3}{4}}(\Sigma)\). Hence the restriction \(\tau_1u|_{\Sigma_-}\in H^{-\frac{3}{2},-\frac{3}{4}}(\Sigma_-)\) and then \(\Lambda_q^{\Sigma_+,\Sigma_-}\) is well-defined. Moreover, by \eqref{2.5}, \eqref{2.7} and \eqref{2.9}, one has
    \begin{align*}
        \lVert r_Tu\rVert_{H^{-1}(M)}+\lVert \tau_1u|_{\Sigma_-}\rVert_{H^{-\frac{3}{2},-\frac{3}{4}}(\Sigma_-)}&\leq C\lVert u\rVert_{\mathcal{H}_+}\\
        &\leq C\left(\lVert u_0\rVert_{H^{-1}(M)}+\lVert f\rVert_{H^{-\frac{1}{2},-\frac{1}{4}}(\Sigma)}\right).
    \end{align*}
    Thus \(\Lambda_q^{\Sigma_+,\Sigma_-}\) is bounded.
\end{proof}

\section{Carleman estimates with boundary terms}
\label{sec3}

This section is devoted to the Carleman estimates with boundary terms. In this and the subsequent sections, we shall employ semiclassical conventions; see \cite{Zworski2012} for more details.

Our objective is to prove two Carleman estimates with boundary terms for the conjugated operators $h^2 e^{-\phi/h} \mathcal{L}_{g,q} e^{\phi/h}$ and $h^2 e^{\phi/h} \mathcal{L}^*_{g,q} e^{-\phi/h}$ in $Q$. Here $\phi(t,x)=x_1+\frac{1}{h}\beta^2t$, where $\beta\in(\frac{1}{\sqrt{3}},1)$ is fixed and $0<h<1$ is a semiclassical parameter. The function \(\phi(t,x)\) constitutes a conventional choice for establishing the Carleman estimate for parabolic operators. However, to decouple the Dirichlet and Neumann data, we must further incorporate an auxiliary mollifying function into \(\phi\). Following the idea of convexification in \cite{Kenigsalo2013}, we introduce two modified weights
\begin{align}
	\phi_{1,\varepsilon}&=x_1-\frac{h}{2\varepsilon}x_1^2+\frac{1}{h}\beta^2t+h\kappa(x)\label{eq:forward-convexified-weight}\\
	\phi_{2,\varepsilon}&=x_1+\frac{h}{2\varepsilon}x_1^2+\frac{1}{h}\beta^2t-h\kappa(x)\label{eq:backward-convexified-weight},
\end{align}
where $\varepsilon>0$ is a small parameter to be fixed and \(\kappa\) is a smooth real-valued function in \(M\) such that \(\partial_\nu\kappa=1\) on \(\partial M\). For the existence of $\kappa$, one may refer to \cite[Section 4]{Kenigsalo2013}. Now we first prove the following Carleman estimate for $\phi_{1,\varepsilon}$.

Due to notational discrepancies between the proofs of these two Carleman estimates, we first present a detailed proof for the estimate associated with \(\phi_{1,\varepsilon}\), while for the other, we only outline the general framework of the proof.

\begin{proposition}\label{P3.1}
	Let \((M,g)\) be product-admissible, and let $\phi(t,x)=x_1+\frac{1}{h}\beta^2t$ and $\phi_{1,\varepsilon}(t,x)$ be the same as in \eqref{eq:forward-convexified-weight} where the smooth real-valued function \(\kappa(x)\) satisfies \(\partial_\nu\kappa=1\). Let $0<T<\infty$ and \(q\in L^\infty(Q)\). There exist constants \(\varepsilon\), \(C\), \(h_0>0\) such that for  \(0<h\leq h_0\), one has 
	\begin{align}\label{3.1}
	    Ch^3&(\lvert\partial_\nu\phi_{1,\varepsilon}\rvert\partial_\nu u_1,\partial_\nu u_1)_{L^2(\{\partial_\nu\phi_{1,\varepsilon}>0\})}+Ch^2(\lVert u_1\rVert^2_{L^2(Q)}+\lVert h\nabla u_1\rVert^2_{L^2(Q)})\notag\\
		&\leq \lVert e^{-\phi/h}h^2\mathcal L_{g,q}e^{\phi/h}u_1\rVert^2_{L^2(Q)}+h^2\lVert u_1(T,x)\rVert^2_{L^2(M)}\notag\\
		&\quad+h^3(\lvert\partial_\nu\phi_{1,\varepsilon}\rvert\partial_\nu u_1,\partial_\nu u_1)_{L^2(\{\partial_\nu\phi_{1,\varepsilon}\leq0\})}
	\end{align}
	for any \(u_1\in C^\infty(\overline Q)\) with \(u_1|_\Sigma=0\) and \(u_1 (0,x)=0\).
\end{proposition}
\begin{proof}
	First we observe that the estimates may be perturbed by zero order terms since this gives rise to an error of the form \(O(h^4)\lVert u_j\rVert^2_{L^2(Q)}\), which may be absorbed in the left-hand side if \(h\) is assumed small enough. Therefore we can neglect the potential \(q(t,x)\). Note that it is enough to prove the estimate for real-valued \(v_1\). Indeed, once the estimate for the operator with \(q=0\) has been established, the complex-valued case follows by applying it separately to the real and imaginary parts. The bounded potential \(q\) is then recovered as a lower-order perturbation. Hence all the scalar products below may be taken to be real-valued. Consider the conjugated operator 
	\begin{align*}
		P_{0,\phi_{1,\varepsilon}}&:=h^2e^{-\phi_{1,\varepsilon}/h}(\partial_t-\Delta_g)e^{\phi_{1,\varepsilon}/h}\\
		&=h^2\partial_t+h\partial_t\phi_{1,\varepsilon}\\
		&\quad-(h^2\Delta_g+2h\langle\nabla\phi_{1,\varepsilon},\nabla\cdot\rangle_g+h\Delta_g\phi_{1,\varepsilon}+\lvert\nabla\phi_{1,\varepsilon}\rvert_g^2)
	\end{align*}
	We denote 
	\begin{align*}
		\tilde{\phi}_{1,\varepsilon}=x_1-\frac{h}{2\varepsilon}x_1^2+\frac{1}{h}\beta^2t.
	\end{align*}
	Then 
	\begin{align*}
		P_{0,\phi_{1,\varepsilon}}&=h^2\partial_t+h\partial_t\phi_{1,\varepsilon}\\
		&\quad-[h^2\Delta_g+(2h\langle\nabla\tilde{\phi}_{1,\varepsilon},\nabla\cdot\rangle_g+h\Delta_g\tilde{\phi}_{1,\varepsilon})\\
		&\quad\quad+(2h^2\langle\nabla\kappa,\nabla\cdot\rangle_g+h^2\Delta_g\kappa)+\lvert\nabla(\tilde{\phi}_{1,\varepsilon}+h\kappa)\rvert_g^2]
	\end{align*}
	Let $v_1\in C^\infty(\overline Q)$ satisfying $v_1|_\Sigma=0$ and $v_1(0,x)=0$. One has
	\begin{align*}
		P_{0,\phi_{1,\varepsilon}}v_1&=\beta^2v_1+h^2\partial_t v_1\\
		&\quad-[h^2\Delta_gv_1+2h(1-\frac{h}{\varepsilon}x_1)\partial_{x_1}v_1-\frac{h^2}{\varepsilon}v_1+(1-\frac{h}{\varepsilon}x_1)^2v_1\\
		&\quad\quad+2h^2\langle\nabla\kappa,\nabla v_1\rangle_g+h^2\Delta_g(\kappa)v_1+h^2\lvert\nabla\kappa\rvert_g^2v_1\\
		&\quad\quad+2h(1-\frac{h}{\varepsilon}x_1)(\partial_{x_1}\kappa)v_1]\\
		&=(h^2\partial_t v_1-2h(1-\frac{h}{\varepsilon}x_1)\partial_{x_1}v_1-2h^2\langle\nabla\kappa,\nabla v_1\rangle_g+\frac{4h^2}{\varepsilon}v_1)\\
		&\quad+[-h^2\Delta_gv_1-(1-\beta^2)v_1-\frac{h^2}{\varepsilon^2}x_1^2v_1+\frac{2h}{\varepsilon}x_1v_1-\frac{3h^2}{\varepsilon}v_1\\
		&\quad\quad-h^2(\Delta_g\kappa)v_1-h^2\lvert\nabla\kappa\rvert_g^2v_1-2h(1-\frac{h}{\varepsilon}x_1)(\partial_{x_1}\kappa)v_1]
	\end{align*}
	We denote
	\begin{align*}
		K(x)&=-(1-\beta^2)-\frac{h^2}{\varepsilon^2}x_1^2+\frac{2h}{\varepsilon}x_1-\frac{3h^2}{\varepsilon}\\
		&\quad-h^2(\Delta_g\kappa(x))-h^2\lvert\nabla\kappa(x)\rvert_g^2-2h(1-\frac{h}{\varepsilon}x_1)(\partial_{x_1}\kappa(x)).
	\end{align*}
	Let
	\begin{align*}
		P_1&:=h^2\partial_t-2h(1-\frac{h}{\varepsilon}x_1)\partial_{x_1}-2h^2\langle\nabla\kappa,\nabla\cdot\rangle_g+\frac{4h^2}{\varepsilon},\\
		P_2&:=-h^2\Delta_g+K(x).
	\end{align*}
	Then one has
	\begin{align*}
		\lVert P_{0,\phi_{1,\varepsilon}}v_1\rVert_{L^2(Q)}^2&=\lVert(P_1+P_2)v_1\rVert_{L^2(Q)}^2\\
		&\geq(P_1v_1,P_2v_1)_{L^2(Q)}\\
		&=(h^2\partial_t v_1,-h^2\Delta_g v_1)_{L^2(Q)}+(h^2\partial_tv_1,K(x)v_1)_{L^2(Q)}\\
		&\quad+(-2h(1-\frac{h}{\varepsilon}x_1)\partial_{x_1}v_1,-h^2\Delta_gv_1)_{L^2(Q)}\\
		&\quad+(-2h(1-\frac{h}{\varepsilon}x_1)\partial_{x_1}v_1,K(x)v_1)_{L^2(Q)}\\
		&\quad+(\frac{4h^2}{\varepsilon}v_1,-h^2\Delta_gv_1)_{L^2(Q)}+(\frac{4h^2}{\varepsilon}v_1,K(x)v_1)_{L^2(Q)}\\
		&\quad+(-2h^2\langle\nabla\kappa(x),\nabla v_1\rangle_g,-h^2\Delta_gv_1)_{L^2(Q)}\\
		&\quad+(-2h^2\langle\nabla\kappa(x),\nabla v_1\rangle_g,K(x)v_1)_{L^2(Q)}\\
		&:=\sum_{j=1}^8 I_j.
	\end{align*}
	Then
	\begin{align*}
		I_1&=\int_{0}^T\int_Mh^2\partial_tv_1(-h^2\Delta_gv_1)dV_gdt\\
        &=-h^4(\int_{0}^T\int_{\partial M}\partial_tv_1\partial_\nu v_1dS_gdt-\int_{0}^T\int_M\langle\nabla(\partial_tv_1),\nabla v_1\rangle_g dV_gdt)\\
		&=\frac{1}{2}h^4\int_{0}^T\int_M\partial_t\lvert\nabla v_1\rvert_g^2dV_gdt\\
		&=\frac{1}{2}h^4\int_M\lvert\nabla v_1(T,x)\rvert_g^2dV_g,\\
	    I_2&=h^2\int_{0}^T\int_M K(x)\partial_tv_1\cdot v_1dV_gdt\\
	    &=\frac{1}{2}h^2\int_MK(x)\lvert v_1(T,x)\rvert^2dV_g\\
	    &=-\frac{1-\beta^2}{2}h^2\lVert v_1(T,x)\rVert_{L^2(M)}^2+O(h^3)\lVert v_1(T,x)\rVert_{L^2(M)}^2,\\
	    I_3&=2h^3\int_{0}^T\int_M(1-\frac{h}{\varepsilon}x_1)\partial_{x_1}v_1\cdot\Delta_g v_1dV_gdt\\
	    &=2h^3(\int_0^T\int_{\partial M}(1-\frac{h}{\varepsilon}x_1)\partial_{x_1}v_1\cdot\partial_\nu v_1dS_gdt\\
	    &\quad-\int_{0}^T\int_M\langle\nabla((1-\frac{h}{\varepsilon}x_1)\partial_{x_1}v_1),\nabla v_1\rangle_g dV_gdt)\\
	    &=2h^3(\int_0^T\int_{\partial M}(1-\frac{h}{\varepsilon}x_1)\partial_{x_1}v_1\cdot\partial_\nu v_1dS_gdt+\int_{0}^T\int_M\frac{h}{\varepsilon}\lvert\partial_{x_1}v_1\rvert^2dV_gdt\\
	    &\quad-\int_{0}^T\int_M(1-\frac{h}{\varepsilon}x_1)\langle\nabla(\partial_{x_1}v_1),\nabla v_1\rangle_g dV_gdt) 
	\end{align*}
	Using the fact that $v_1|_\Sigma=0$, we deduce that $\nabla v_1|_\Sigma=(\partial_\nu v_1)\nu$. Moreover, we have 
	\begin{align*}
		\partial_{x_1}v_1|_\Sigma=\left\langle\nabla v_1,\frac{\partial}{\partial_{x_1}}\right\rangle_g\bigg|_\Sigma=\partial_\nu v_1\left\langle\nu,\frac{\partial}{\partial_{x_1}}\right\rangle_g.
	\end{align*}
	Denote $\nu_1=\left\langle\nu,\frac{\partial}{\partial_{x_1}}\right\rangle_g$. It follows that
	\begin{align*}
		I_3&=2h^3(\int_0^T\int_{\partial M}(1-\frac{h}{\varepsilon}x_1)\lvert\partial_\nu v_1\rvert^2 \nu_1 dS_gdt+\frac{h}{\varepsilon}\int_{0}^T\int_M\lvert\partial_{x_1}v_1\rvert^2dV_gdt\\
		&\quad-\frac{1}{2}\int_0^T\int_M(1-\frac{h}{\varepsilon}x_1)\partial_{x_1}\lvert\nabla v_1\rvert_g^2dV_gdt)\\
		&=2h^3(\int_0^T\int_{\partial M}(1-\frac{h}{\varepsilon}x_1)\lvert\partial_\nu v_1\rvert^2 \nu_1 dS_gdt+\frac{h}{\varepsilon}\int_{0}^T\int_M\lvert\partial_{x_1}v_1\rvert^2dV_gdt\\
		&\quad-\frac{1}{2}\int_0^T\int_{\partial M}(1-\frac{h}{\varepsilon}x_1)\lvert\nabla v_1\rvert_g^2\nu_1dS_gdt-\frac{h}{2\varepsilon}\int_0^T\int_M\lvert\nabla v_1\rvert_g^2dV_gdt)\\
		&=2h^3(\frac{1}{2}\int_0^T\int_{\partial M}(1-\frac{h}{\varepsilon}x_1)\lvert\partial_\nu v_1\rvert^2 \nu_1 dS_gdt+\frac{h}{\varepsilon}\int_{0}^T\int_M\lvert\partial_{x_1}v_1\rvert^2dV_gdt\\
		&\quad-\frac{h}{2\varepsilon}\int_0^T\int_M\lvert\nabla v_1\rvert_g^2dV_gdt)\\
		&\geq h^3\int_0^T\int_{\partial M}(1-\frac{h}{\varepsilon}x_1)\lvert\partial_\nu v_1\rvert^2 \nu_1 dS_gdt-\frac{h^4}{\varepsilon}\int_0^T\int_M\lvert\nabla v_1\rvert_g^2dV_gdt.
	\end{align*}
	In the same way, integrating by parts gives
	\begin{align*}
		I_4&=h\int_0^T\int_M\partial_{x_1}((1-\frac{h}{\varepsilon}x_1)K(x))\lvert v_1\rvert^2dV_gdt\\
		&=-\frac{h^2}{\varepsilon}\int_{0}^T\int_M[-(1-\beta^2)-\frac{h^2}{\varepsilon^2}x_1^2+\frac{2h}{\varepsilon}x_1-\frac{3h^2}{\varepsilon}\\
		&\quad-h^2(\Delta_g\kappa(x))-h^2\lvert\nabla\kappa(x)\rvert_g^2-2h(1-\frac{h}{\varepsilon}x_1)(\partial_{x_1}\kappa(x))]\lvert v_1\rvert^2dV_gdt\\
		&\quad+h\int_0^T\int_M[-\frac{2h^2}{\varepsilon^2}x_1+\frac{2h}{\varepsilon}-h^2\partial_{x_1}(\Delta_g\kappa(x))-h^2\partial_{x_1}\lvert\nabla\kappa(x)\rvert_g^2\\
		&\quad-2h(1-\frac{h}{\varepsilon}x_1)\partial_{x_1}^2\kappa(x)+\frac{2h^2}{\varepsilon}\partial_{x_1}\kappa(x)](1-\frac{h}{\varepsilon}x_1)\lvert v_1\rvert^2dV_gdt\\
		&=\int_0^T\int_M(\frac{h^2}{\varepsilon}(1-\beta^2)+\frac{2h^2}{\varepsilon}-2h^2\partial_{x_1}^2\kappa(x))\lvert v_1\rvert^2dV_gdt+O(h^3)\lVert v_1\rVert_{L^2(Q)}^2,\\
		I_5&=\frac{4h^4}{\varepsilon}\int_0^T\int_M\lvert \nabla v_1\rvert_g^2dV_gdt.
	\end{align*}
	A direct calculation gives
	\begin{align*}
		I_6=\frac{4h^2}{\varepsilon}(-(1-\beta^2))\lVert v_1\rVert_{L^2(Q)}^2+O(h^3)\lVert v_1\rVert_{L^2(Q)}^2.
	\end{align*}
	Let $H_\cdot$ denote the Hessian matrix of a function, which is a second-order tensor. Then 
	\begin{align*}
		I_7&=2h^4\int_0^T\int_{\partial M}\langle\nabla\kappa(x),\nabla v_1\rangle_g\cdot\partial_\nu v_1dS_gdt\\
		&\quad-2h^4\int_0^T\int_M\left\langle\nabla\langle\nabla\kappa(x),\nabla v_1\rangle_g,\nabla v_1\right\rangle_g dV_gdt\\
		&=2h^4\int_0^T\int_{\partial M}\partial_\nu\kappa(x)\cdot\lvert\partial_\nu v_1\rvert^2dS_gdt-2h^4\int_0^T\int_MH_\kappa(\nabla v_1,\nabla v_1)dV_gdt\\
		&\quad-2h^4\int_0^T\int_M H_{v_1}(\nabla\kappa,\nabla v_1)dV_gdt\\
		&=2h^4\int_0^T\int_{\partial M}\partial_\nu\kappa(x)\cdot\lvert\partial_\nu v_1\rvert^2dS_gdt-2h^4\int_0^T\int_MH_\kappa(\nabla v_1,\nabla v_1)dV_gdt\\
		&\quad-h^4\int_0^T\int_M \langle\nabla\kappa,\nabla(\lvert\nabla v_1\rvert_g^2)\rangle_g dV_gdt.
	\end{align*}
    Integrating by parts gives that
    \begin{align*}
    	h^4\int_0^T\int_M \langle\nabla\kappa,\nabla(\lvert\nabla v_1\rvert_g^2)\rangle_g dV_gdt&=h^4\int_0^T\int_{\partial M}\partial_\nu\kappa(x)\cdot\lvert\partial_\nu v_1\rvert^2dS_gdt\\
    	&\quad-h^4\int_0^T\int_M\Delta_g\kappa(x)\lvert\nabla v_1\rvert_g^2dV_gdt.
    \end{align*}
    Thus we get
    \begin{align*}
    	I_7=&h^4\int_0^T\int_{\partial M}\partial_\nu\kappa(x)\cdot\lvert\partial_\nu v_1\rvert^2dS_gdt+h^4\int_0^T\int_M\Delta_g\kappa(x)\lvert\nabla v_1\rvert_g^2dV_gdt\\
    	&-2h^4\int_0^T\int_MH_\kappa(\nabla v_1,\nabla v_1)dV_gdt.
    \end{align*}
    Finally, 
    \begin{align*}
    	I_8=&-h^2\int_0^T\int_M\langle K(x)\nabla\kappa(x),\nabla\lvert v_1\rvert^2\rangle_g dV_gdt\\
    	=&h^2\int_0^T\int_M \mathrm{div}_g(K(x)\nabla\kappa(x))\lvert v_1\rvert^2dV_gdt\\
    	=&h^2\int_0^T\int_M(-(1-\beta^2))(\Delta_g\kappa(x))\lvert v_1\rvert^2dV_gdt+O(h^3)\lVert v_1\rVert_{L^2(Q)}^2.
    \end{align*}
    Combining the calculations for \(I_1\) through \(I_8\), we get
    \begin{align}\label{3.2}
    	\lVert P_{0,\phi_{1,\varepsilon}}v_1\rVert_{L^2(Q)}^2\geq& \frac{1}{2}h^4\int_M\lvert\nabla v_1(T,x)\rvert_g^2dV_g\notag\\
    	&-\frac{1-\beta^2}{2}h^2\lVert v_1(T,x)\rVert_{L^2(M)}^2+O(h^3)\lVert v_1(T,x)\rVert_{L^2(M)}^2\notag\\
    	&+h^2\int_0^T\int_M[\frac{3\beta^2-1}{\varepsilon}-2\partial_{x_1}^2\kappa(x)-(1-\beta^2)\Delta_g\kappa(x)]\lvert v_1\rvert^2dV_gdt\notag\\
    	&+h^4\int_0^T\int_M(\frac{3}{\varepsilon}+\Delta_g\kappa)\lvert\nabla v_1\rvert_g^2dV_gdt\notag\\
    	&-2h^4\int_0^T\int_MH_\kappa(\nabla v_1,\nabla v_1)dV_gdt+O(h^3)\lVert v_1\rVert_{L^2(Q)}^2\notag\\
    	&+h^3\int_0^T\int_{\partial M}\partial_\nu\phi_{1,\varepsilon}\lvert\partial_\nu v_1\rvert^2dS_gdt.
    \end{align}
    Since \(\kappa(x)\) is smooth on \(M\), there exists a constant \(C_\kappa\) independent of \(h\) and \(\varepsilon\), such that
    \begin{align*}
    	2h^4\left\lvert\int_0^T\int_MH_\kappa(\nabla v_1,\nabla v_1)dV_gdt\right\rvert\leq C_\kappa h^4\lVert\nabla v_1\rVert_{L^2(Q)}^2.
    \end{align*}
    We choose \(\varepsilon>0\) such that for some constant \(C_1>0\),
    \begin{align*}
    	\frac{3\beta^2-1}{\varepsilon}-2\partial_{x_1}^2\kappa(x)-(1-\beta^2)\Delta_g\kappa(x)&\geq C_1\\
    	\frac{3}{\varepsilon}+\Delta_g\kappa-C_\kappa\geq C_1.
    \end{align*}
    Then for \(h_0>0\) small enough, there exists a constant $C_2>0$ independent of \(h<h_0\), such that
    \begin{align}\label{3.3}
    	&\lVert P_{0,\phi_{1,\varepsilon}}v_1\rVert_{L^2(Q)}^2+h^2\lVert v_1(T,x)\rVert_{L^2(M)}^2+h^3\int_{\{\partial_\nu\phi_{1,\varepsilon}\leq0\}}\lvert\partial_\nu\phi_{1,\varepsilon}\rvert\lvert\partial_\nu v_1\rvert^2dS_gdt\notag\\
    	&\geq C_2h^2(\lVert v_1\rVert_{L^2(Q)}^2+\lVert h\nabla v_1\rVert_{L^2(Q)}^2)+C_2h^3\int_{\{\partial_\nu\phi_{1,\varepsilon}>0\}}\lvert\partial_\nu\phi_{1,\varepsilon}\rvert\lvert\partial_\nu v_1\rvert^2dS_gdt.
    \end{align}
    Let \(u_1=e^{-\frac{1}{2\varepsilon}x_1^2+\kappa(x)}v_1\). Since \(e^{\frac{1}{2\varepsilon}x_1^2-\kappa(x)}\) and \(\nabla e^{\frac{1}{2\varepsilon}x_1^2-\kappa(x)}\) are both bounded on \(Q\), there exists a constant \(C>0\) such that for \(h<h_0\), one has
    \begin{align}\label{3.4}
    	&\lVert e^{-\frac{\phi}{h}}h^2(\partial_t-\Delta_g)e^\frac{\phi}{h}u_1\rVert_{L^2(Q)}^2\notag\\
    	&\quad+h^2\lVert u_1(T,x)\rVert_{L^2(M)}^2+h^3(\lvert\partial_\nu\phi_{1,\varepsilon}\rvert\partial_\nu u_1,\partial_\nu u_1)_{L^2(\{\partial_\nu\phi_{1,\varepsilon}\leq0\})}\notag\\
    	&\geq Ch^2(\lVert u_1\rVert_{L^2(Q)}^2+\lVert h\nabla u_1\rVert_{L^2(Q)}^2)+Ch^3(\lvert\partial_\nu\phi_{1,\varepsilon}\rvert\partial_\nu u_1,\partial_\nu u_1)_{L^2(\{\partial_\nu\phi_{1,\varepsilon}>0\})}
    \end{align}
    This completes the proof.
\end{proof}
Next, we prove the Carleman estimate concerning \(\phi_{2,\varepsilon}\).
\begin{proposition}\label{P3.2}
	Let \((M,g)\) be product-admissible, and let $\phi(t,x)=x_1+\frac{1}{h}\beta^2t$ and $\phi_{2,\varepsilon}(t,x)$ be the same as in \eqref{eq:backward-convexified-weight} where the smooth real-valued function \(\kappa(x)\) satisfies \(\partial_\nu\kappa=1\). Let $0<T<\infty$ and \(q\in L^\infty(Q)\). There exist constants \(\varepsilon\), \(C'\), \(h_0>0\) such that for  \(0<h\leq h_0\), one has 
	\begin{align}\label{3.5}
		C'h^3&(\lvert\partial_\nu\phi_{2,\varepsilon}\rvert\partial_\nu u_2,\partial_\nu u_2)_{L^2(\{\partial_\nu\phi_{2,\varepsilon}<0\})}+C'h^2(\lVert u_2\rVert^2_{L^2(Q)}+\lVert h\nabla u_2\rVert^2_{L^2(Q)})\notag\\
		&\leq \lVert e^{\phi/h}h^2\mathcal L^*_{g,q}e^{-\phi/h}u_2\rVert^2_{L^2(Q)}+h^2\lVert u_2(0,x)\rVert^2_{L^2(M)}\notag\\
		&\quad+h^3(\lvert\partial_\nu\phi_{2,\varepsilon}\rvert\partial_\nu u_2,\partial_\nu u_2)_{L^2(\{\partial_\nu\phi_{2,\varepsilon}\geq0\})}
	\end{align}
	for any \(u_2\in C^\infty(\overline{Q})\) with \(u_2|_\Sigma=0\) and \(u_2 (T,x)=0\).
\end{proposition}
\begin{proof}
	The proof proceeds in a manner largely identical to that of Proposition \ref{P3.1}. However, for the sake of completeness and to illustrate how sign changes in the functions and operators affect the argument, we will give a sketch of the proof of this proposition.
	
	First we neglect the potential \(\bar{q}(t,x)\) and denote the conjugated operator 
	\begin{align*}
			P^*_{0,\phi_{2,\varepsilon}}&=h^2e^{\phi_{2,\varepsilon}/h}(-\partial_t-\Delta_g)e^{-\phi_{2,\varepsilon}/h}\\
		&=-h^2\partial_t+h\partial_t\phi_{2,\varepsilon}\\
		&\quad-(h^2\Delta_g-2h\langle\nabla\phi_{2,\varepsilon},\nabla\cdot\rangle_g-h\Delta_g\phi_{2,\varepsilon}+\lvert\nabla\phi_{2,\varepsilon}\rvert_g^2)
	\end{align*}
	Let \(v_2\in C^\infty(\overline{Q})\) with \(v_2|_\Sigma=0\) and \(v_2(T,x)=0\). Then 
	\begin{align*}
		P^*_{0,\phi_{2,\varepsilon}}v_2=&(-h^2\partial_t v_2+2h(1+\frac{h}{\varepsilon}x_1)\partial_{x_1}v_2+\frac{4h^2}{\varepsilon}v_2-2h^2\langle\nabla\kappa,\nabla v_2\rangle_g)\\
		&+(-h^2\Delta_gv_2-(1-\beta^2)v_2-\frac{h^2}{\varepsilon^2}x_1^2v_2-\frac{2h}{\varepsilon}x_1v_2-\frac{3h^2}{\varepsilon}v_2\\
		&\quad-h^2(\Delta_g\kappa)v_2-h^2\lvert\nabla\kappa(x)\rvert_g^2v_2+2h(1+\frac{h}{\varepsilon}x_1)\partial_{x_1}\kappa(x)\cdot v_2)\\
		:=&P_1^*v_2+P^*_2v_2.
	\end{align*}
	where 
	\begin{align*}
		P_1^*&:=-h^2\partial_t+2h(1+\frac{h}{\varepsilon}x_1)\partial_{x_1}+\frac{4h^2}{\varepsilon}-2h^2\langle\nabla\kappa,\nabla \cdot\rangle_g,\\
		P^*_2&:=-h^2\Delta_{g}+K'(x),
	\end{align*}
	and
	\begin{align*}
		K'(x)&=-(1-\beta^2)-\frac{h^2}{\varepsilon^2}x_1^2-\frac{2h}{\varepsilon}x_1-\frac{3h^2}{\varepsilon}\\
		&\quad-h^2(\Delta_g\kappa)-h^2\lvert\nabla\kappa(x)\rvert_g^2+2h(1+\frac{h}{\varepsilon}x_1)\partial_{x_1}\kappa(x).
	\end{align*}
	We have
	\begin{align*}
		\lVert P^*_{0,\phi_{2,\varepsilon}}v_2\rVert_{L^2(Q)}^2\geq&(P^*_1v_2,P^*_2v_2)_{L^2(Q)}\\
		=&(-h^2\partial_tv_2,-h^2\Delta_g v_2)_{L^2(Q)}+(-h^2\partial_tv_2,K'(x)v_2)_{L^2(Q)}\\
		&+(2h(1+\frac{h}{\varepsilon}x_1)\partial_{x_1}v_2,-h^2\Delta_g v_2)_{L^2(Q)}\\
		&+(2h(1+\frac{h}{\varepsilon}x_1)\partial_{x_1}v_2,K'(x)v_2)_{L^2(Q)}\\
		&+(\frac{4h^2}{\varepsilon}v_2,-h^2\Delta_gv_2)_{L^2(Q)}+(\frac{4h^2}{\varepsilon}v_2,K'(x)v_2)_{L^2(Q)}\\
		&+(-2h^2\langle\nabla\kappa(x),\nabla v_2\rangle_g,-h^2\Delta_gv_2)_{L^2(Q)}\\
		&+(-2h^2\langle\nabla\kappa(x),\nabla v_2\rangle_g,K'(x)v_2)_{L^2(Q)}\\
		:=&\sum_{j=1}^8I'_j.
	\end{align*}
	Then
	\begin{align*}
		I'_1=&\frac{1}{2}h^4\int_M\lvert\nabla v_2(0,x)\rvert_g^2dV_g,\\
		I_2'=&-\frac{1-\beta^2}{2}h^2\int_M\lvert v_2(0,x)\rvert^2dV_g+O(h^3)\lVert v_2(0,x)\rVert_{L^2(M)}^2,\\
		I_3'=&-h^3\int_0^T\int_{\partial M}(1+\frac{h}{\varepsilon}x_1)\nu_1\lvert\partial_\nu v_2\rvert^2dS_gdt\\
		&+\frac{2h^4}{\varepsilon}\lVert\partial_{x_1} v_2\rVert_{L^2(Q)}^2-\frac{h^4}{\varepsilon}\lVert\nabla v_2\rVert_{L^2(Q)}^2\\
		&\geq -h^3\int_0^T\int_{\partial M}(1+\frac{h}{\varepsilon}x_1)\nu_1\lvert\partial_\nu v_2\rvert^2dS_gdt-\frac{h^4}{\varepsilon}\lVert\nabla v_2\rVert_{L^2(Q)}^2,\\
		I_4'=&-h\int_0^T\int_M\partial_{x_1}((1+\frac{h}{\varepsilon}x_1)K'(x))\lvert v_2\rvert^2dV_gdt\\
		=&\int_0^T\int_M(\frac{h^2}{\varepsilon}(1-\beta^2)+\frac{2h^2}{\varepsilon}-2h^2\partial_{x_1}^2\kappa(x))\lvert v_2\rvert^2dV_gdt+O(h^3)\lVert v_2\rVert_{L^2(Q)}^2,\\
		I_5'=&\frac{4h^4}{\varepsilon}\int_0^T\int_M\lvert \nabla v_2\rvert_g^2dV_gdt,\\
		I_6'=&\frac{4h^2}{\varepsilon}(-(1-\beta^2))\lVert v_2\rVert_{L^2(Q)}^2+O(h^3)\lVert v_2\rVert_{L^2(Q)}^2,\\
		I_7'=&h^4\int_0^T\int_{\partial M}\partial_\nu\kappa(x)\cdot\lvert\partial_\nu v_2\rvert^2dS_gdt+h^4\int_0^T\int_M\Delta_g\kappa(x)\lvert\nabla v_2\rvert_g^2dV_gdt\\
		&-2h^4\int_0^T\int_MH_\kappa(\nabla v_2,\nabla v_2)dV_gdt,\\
		I_8'=&h^2\int_0^T\int_M(-(1-\beta^2))(\Delta_g\kappa(x))\lvert v_2\rvert^2dV_gdt+O(h^3)\lVert v_2\rVert_{L^2(Q)}^2.
	\end{align*}
	Combining the calculations above gives
	\begin{align}\label{3.6}
		\lVert P^*_{0,\phi_{2,\varepsilon}}v_2\rVert_{L^2(Q)}^2\geq&\frac{1}{2}h^4\int_M\lvert\nabla v_2(0,x)\rvert_g^2dV_g\notag\\
		&-\frac{1-\beta^2}{2}h^2\int_M\lvert v_2(0,x)\rvert^2dV_g+O(h^3)\lVert v_2(0,x)\rVert_{L^2(M)}^2\notag\\
		&+h^2\int_0^T\int_M(\frac{3\beta^2-1}{\varepsilon}-2\partial_{x_1}^2\kappa(x)-(1-\beta^2)\Delta_g\kappa(x))\lvert v_2\rvert^2dV_gdt\notag\\
		&+h^4\int_0^T\int_M(\frac{3}{\varepsilon}+\Delta_g\kappa(x))\lvert\nabla v_2\rvert_g^2dV_gdt\notag\\
		&-2h^4\int_0^T\int_MH_\kappa(\nabla v_2,\nabla v_2)dV_gdt+O(h^3)\lVert v_2\rVert_{L^2(Q)}^2\notag\\
		&-h^3\int_0^T\int_{\partial M}\partial_\nu\phi_{2,\varepsilon}\lvert \partial_\nu v_2\rvert^2dS_gdt.
	\end{align}
	  Let \(u_2=e^{-\frac{1}{2\varepsilon}x_1^2+\kappa(x)}v_2\). Then the proposition can be proved by following the same argument as in Proposition \ref{P3.1}.
\end{proof}

Next we pass from \(\phi_{j,\varepsilon}\) to \(\phi\) for $j=1,2$ in the boundary terms of \eqref{3.1} and \eqref{3.5} by the special properties of \(\phi_{j,\varepsilon}\) on \(\Sigma\). More precisely, we will prove that 
\begin{proposition}\label{P3.3}
	Let \((M,g)\) be product-admissible. Let \(q\in L^\infty(Q)\). There exist constants \(C_{0,1},C_{0,2}>0\) and \(h_0>0\), such that whenever \(0<h\leq h_0\) and \(\delta>0\), for the weight 
	\begin{align*}
		\phi(t,x)=x_1+\frac{1}{h}\beta^2t
	\end{align*}
	one has
	\begin{align}\label{3.7}
		C_{0,1}({\delta h^3}\lVert \partial_\nu u_1&\rVert^2_{L^2(\{\partial_\nu\phi\geq\delta\})}+{h^4}\lVert\partial_\nu u_1\rVert^2_{L^2(\{-\frac{h}{3}<\partial_\nu\phi<\delta\})})\notag\\
		&\quad+C_{0,1}{h^2}(\lVert u_1\rVert^2_{L^2(Q)}+\lVert h\nabla u_1\rVert^2_{L^2(Q)})\notag\\
		&\leq\lVert e^{-\phi/h}h^2\mathcal L_{g,q}e^{\phi/h}u_1\rVert^2_{L^2(Q)}+h^2\lVert u_1(T,x)\rVert^2_{L^2(M)}\notag\\
		&\quad+h^3\lVert\partial_\nu u_1\rVert^2_{L^2(\{\partial_\nu \phi\leq-\frac{h}{3}\})}
	\end{align}
	for any \(u_1\in C^\infty(\overline{Q})\) with \(u_1|_\Sigma=0\) and \(u_1(0,x)=0\) for \(x\in M\), and 
	\begin{align}\label{3.8}
		C_{0,2}({\delta h^3}\lVert \partial_\nu u_2&\rVert^2_{L^2(\{\partial_\nu\phi\leq-\delta\})}+{h^4}\lVert\partial_\nu u_2\rVert^2_{L^2(\{-\delta<\partial_\nu\phi<\frac{h}{3}\})})\notag\\
		&\quad+C_{0,2}{h^2}(\lVert u_2\rVert^2_{L^2(Q)}+\lVert h\nabla u_2\rVert^2_{L^2(Q)})\notag\\
		&\leq\lVert e^{\phi/h}h^2\mathcal L^*_{g,q}e^{-\phi/h}u_2\rVert^2_{L^2(Q)}+h^2\lVert u_2(0,x)\rVert^2_{L^2(M)}\notag\\
		&\quad+h^3\lVert\partial_\nu u_2\rVert^2_{L^2(\{\partial_\nu \phi\geq\frac{h}{3}\})}
	\end{align}
	for any \(u_2\in C^\infty(\overline{Q})\) with \(u_2|_\Sigma=0\) and \(u_2(T,x)=0\) for \(x\in M\).
\end{proposition}
\begin{proof}
	We first give the proof of \eqref{3.7}. We have
	\begin{align*}
		\partial_\nu\phi_{1,\varepsilon}&=(1-\frac{h}{\varepsilon}\varphi)\partial_\nu\varphi+h.
	\end{align*}
	We choose \(h_0\) so small that whenever \(h\leq h_0\), for \(x\in M\),
	\begin{align*}
		\frac{1}{2}\leq 1\mp\frac{h}{\varepsilon}\varphi\leq\frac{3}{2}.
	\end{align*}
	Let \(\delta>0\). Note that, since \(\partial_\nu\phi=\partial_\nu\varphi\), the set \(\{(t,x)\in \Sigma;\partial_\nu\phi\geq\delta\}=(0,T)\times\{x\in\partial M;\partial_\nu\varphi\geq\delta\}\). Then we have
	\begin{align*}
		(1-\frac{h}{\varepsilon}\varphi)\partial_\nu\varphi+h\geq\frac{1}{2}\delta+h\geq\frac{1}{2}\delta
	\end{align*}
	on this set. It follows that 
	\begin{align*}
		h^3(\lvert\partial_\nu\phi_{1,\varepsilon}\rvert\partial_\nu u_1,\partial_\nu u_1)_{L^2(\{\partial_\nu\phi\geq\delta\})}\geq \frac{\delta}{2} h^3\lVert \partial_\nu u_1\rVert^2_{L^2(\{\partial_\nu\phi\geq\delta\})}.
	\end{align*}
	On the set \(\{(t,x)\in \Sigma;-\frac{h}{3}<\partial_\nu\phi<\delta\}\), when \(\partial_\nu\phi\geq0\), it is obvious that \(\partial_\nu\phi_{1,\varepsilon}\geq h\); and when \(-\frac{1}{3}h\leq\partial_\nu\phi<0\), one has $\partial_\nu\phi_{1,\varepsilon}\geq-\frac{1}{2}h+h=\frac{1}{2}h$. Thus \(\lvert\partial_\nu\phi_{1,\varepsilon}\rvert\geq\frac{1}{2}h\) on this set. It follows that
	\begin{align*}
		h^3(\lvert\partial_\nu\phi_{1,\varepsilon}\rvert\partial_\nu u_1,\partial_\nu u_1)_{L^2(\{-\frac{h}{3}<\partial_\nu\phi<\delta\})}\geq\frac{h^4}{2}\lVert \partial_\nu u_1\rVert^2_{L^2(\{-\frac{h}{3}<\partial_\nu\phi<\delta\})}.
	\end{align*}
	Moreover, one may conclude that \(\{\partial_\nu\phi>-\frac{1}{3}h\}\subset\{\partial_\nu\phi_{1,\varepsilon}>0\}\) and \(\{\partial_\nu\phi_{1,\varepsilon}\leq0\}\subset\{\partial_\nu\phi\leq-\frac{1}{3}h\}\). Thus we get
	\begin{align*}
		h^3(\lvert\partial_\nu\phi_{1,\varepsilon}\rvert\partial_\nu u_1,\partial_\nu u_1)&_{L^2(\{\partial_\nu\phi_{1,\varepsilon}>0\})}\\
		&\geq h^3(\lvert\partial_\nu\phi_{1,\varepsilon}\rvert\partial_\nu u_1,\partial_\nu u_1)_{L^2(\{\partial_\nu\phi>-\frac{1}{3}h\})}\\
		&\geq \frac{\delta}{2} h^3\lVert \partial_\nu u_1\rVert^2_{L^2(\{\partial_\nu\phi\geq\delta\})}+\frac{h^4}{2}\lVert \partial_\nu u_1\rVert^2_{L^2(\{-\frac{h}{3}<\partial_\nu\phi<\delta\})}
	\end{align*}
	and
	\begin{align*}
		h^3(\lvert\partial_\nu\phi_{1,\varepsilon}\rvert\partial_\nu u_1,\partial_\nu u_1)&_{L^2(\{\partial_\nu\phi_{1,\varepsilon}\leq0\})}\leq h^3 C_{1,\varepsilon}\lVert\partial_\nu u_1\rVert^2_{L^2(\{\partial_\nu\phi\leq-\frac{1}{3}h\})}
	\end{align*}
    where \(C_{1,\varepsilon}:=\sup_{\substack{0<h\leq h_0\\(t,x)\in\Sigma}}\left|\partial_\nu\phi_{1,\varepsilon}(t,x)\right|<\infty.\)
	Therefore, after replacing \(C\) in \eqref{3.1} by some constant \(C_{0,1}\) depending on \(C\) and \(C_{1,\varepsilon}\), we complete the proof of \eqref{3.7}. 
	
	Next we prove \eqref{3.8}. Since
	\begin{align*}
		\partial_\nu\phi_{2,\varepsilon}=(1+\frac{h}{\varepsilon}\varphi)\partial_\nu\varphi-h.
	\end{align*}
	A similar argument gives 
	\begin{align*}
		\partial_\nu\phi_{2,\varepsilon}\leq-\frac{\delta}{2}
	\end{align*}
	on the set \(\{(t,x)\in\Sigma;\partial_\nu\phi\leq-\delta\}\), and
	\begin{align*}
		\partial_\nu\phi_{2,\varepsilon}\leq-\frac{h}{2}
	\end{align*}
	on the set \(\{(t,x)\in\Sigma;-\delta<\partial_\nu\phi<\frac{h}{3}\}\). It follows that 
	\begin{align*}
		h^3(\lvert\partial_\nu\phi_{2,\varepsilon}\rvert\partial_\nu u_2,\partial_\nu u_2)_{L^2(\{\partial_\nu\phi\leq-\delta\})}&\geq \frac{\delta}{2} h^3\lVert \partial_\nu u_2\rVert^2_{L^2(\{\partial_\nu\phi\leq-\delta\})}\\
		h^3(\lvert\partial_\nu\phi_{2,\varepsilon}\rvert\partial_\nu u_2,\partial_\nu u_2)_{L^2(\{-\delta<\partial_\nu\phi<\frac{h}{3}\})}&\geq\frac{h^4}{2}\lVert \partial_\nu u_2\rVert^2_{L^2(\{-\delta<\partial_\nu\phi<\frac{h}{3}\})}
	\end{align*}
	Similarly, one has \(\{\partial_\nu\phi<\frac{1}{3}h\}\subset\{\partial_\nu\phi_{2,\varepsilon}<0\}\) and \(\{\partial_\nu\phi_{2,\varepsilon}\geq0\}\subset\{\partial_\nu\phi\geq\frac{1}{3}h\}\). It follows that 
	\begin{align*}
		h^3(\lvert\partial_\nu\phi_{2,\varepsilon}\rvert\partial_\nu u_2,\partial_\nu u_2)&_{L^2(\{\partial_\nu\phi_{2,\varepsilon}<0\})}\\
		&\geq h^3(\lvert\partial_\nu\phi_{2,\varepsilon}\rvert\partial_\nu u_2,\partial_\nu u_2)_{L^2(\{\partial_\nu\phi<\frac{1}{3}h\})}\\
		&\geq \frac{\delta}{2} h^3\lVert \partial_\nu u_2\rVert^2_{L^2(\{\partial_\nu\phi\leq-\delta\})}+\frac{h^4}{2}\lVert \partial_\nu u_2\rVert^2_{L^2(\{-\delta<\partial_\nu\phi<\frac{h}{3}\})}
	\end{align*} 
	and
	\begin{align*}
		h^3(\lvert\partial_\nu\phi_{2,\varepsilon}\rvert\partial_\nu u_2,\partial_\nu u_2)&_{L^2(\{\partial_\nu\phi_{2,\varepsilon}\geq0\})}\leq h^3C_{2,\varepsilon}\lVert\partial_\nu u_2\rVert^2_{L^2(\{\partial_\nu\phi\geq\frac{1}{3}h\})}
	\end{align*}
	where \(C_{2,\varepsilon}:=\sup_{\substack{0<h\leq h_0\\(t,x)\in\Sigma}}\left|\partial_\nu\phi_{2,\varepsilon}(t,x)\right|<\infty\). Therefore, after replacing \(C'\) by \(C_{0,2}>0\) depending on \(C'\) and \(C_{2,\varepsilon}\), we obtain \eqref{3.8}.
\end{proof}

At the end of this section, we  prove a solvability result from the Carleman estimate in a standard way by duality, which guarantees the existence of correction terms of the CGO solutions we desire.
\begin{proposition}\label{P3.4}
Let \((M,g)\) be product-admissible, and let \(\phi(t,x)=x_1+\frac{1}{h}\beta^2t\) and \(q\in L^\infty(Q)\). Then there exists constants \(C_0>0\) and \(h_0>0\) such that, whenever \(0<h\leq h_0\) and \(\delta>0\), for any \(f_1\in L^2(Q)\) and \(f_{1,-}\in L^2(S_{1,-}\cup S_{1,0})\), there exists
\(u_1\in L^2(Q)\) satisfying \(e^{\phi/h}u_1\in\mathcal H_+\) and \(\tau_0(e^{\phi/h}u_1)\in L^2(\Sigma)\) such that
\begin{align*}
 e^{-\phi/h}\mathcal L_{g,q}(e^{\phi/h}u_1)
   &=f_1\qquad\text{in }Q,\\
 \tau_0(e^{\phi/h}u_1)|_{S_{1,-}\cup S_{1,0}}
   &=e^{\phi/h}f_{1,-},
\end{align*}
and
\begin{equation}\label{3.9}
\begin{aligned}
 \|u_1\|_{L^2(Q)}
 \leq \frac{1}{C_0}\bigg(&h\|f_1\|_{L^2(Q)}
 +\left(\frac{h}{\delta}\right)^{\!1/2}
 \|f_{1,-}|_{S_{1,-}}\|_{L^2(S_{1,-})}
 \\[-0.2em]
 &+\|f_{1,-}|_{S_{1,0}}\|_{L^2(S_{1,0})}\bigg),
\end{aligned}
\end{equation}
where
\[
 S_{1,-}=\{\partial_\nu\phi\leq-\delta\},\quad
 S_{1,0}=\{-\delta<\partial_\nu\phi<\tfrac13h\},\quad
 S_{1,+}=\{\partial_\nu\phi\geq\tfrac13h\};
\]
and, for any \(f_2\in L^2(Q)\) and
\(f_{2,+}\in L^2(S_{2,+}\cup S_{2,0})\), there exists
\(u_2\in L^2(Q)\) satisfying \(e^{-\phi/h}u_2\in\mathcal H_-\) and
\(\tau_0(e^{-\phi/h}u_2)\in L^2(\Sigma)\) such that
\begin{align*}
 e^{\phi/h}\mathcal L^*_{g,q}(e^{-\phi/h}u_2)
   &=f_2 \qquad\text{in }Q,\\
 \tau_0(e^{-\phi/h}u_2)|_{S_{2,+}\cup S_{2,0}}
   &=e^{-\phi/h}f_{2,+},
\end{align*}
and
\begin{equation}\label{3.10}
\begin{aligned}
 \|u_2\|_{L^2(Q)}
 \leq \frac{1}{C_0}\bigg(&h\|f_2\|_{L^2(Q)}
 +\left(\frac{h}{\delta}\right)^{\!1/2}
 \|f_{2,+}|_{S_{2,+}}\|_{L^2(S_{2,+})}
 \\[-0.2em]
 &+\|f_{2,+}|_{S_{2,0}}\|_{L^2(S_{2,0})}\bigg),
\end{aligned}
\end{equation}
where
\[
 S_{2,-}=\{\partial_\nu\phi\leq-\tfrac13h\},\quad
 S_{2,0}=\{-\tfrac13h<\partial_\nu\phi<\delta\},\quad
 S_{2,+}=\{\partial_\nu\phi\geq\delta\}.
\]
\end{proposition}

\begin{proof}
We prove only the assertion concerning \(u_1\). The existence of \(u_2\)
follows from the same argument with the time direction reversed. We use the
convention that inner products on complex Hilbert spaces are conjugate-linear
in the first argument and linear in the second.

Set
\(L_1:=e^{\phi/h}\mathcal L^*_{g,q}e^{-\phi/h}.\)
Let
\[
 \mathcal V_1:=
 \left\{v_1\in C^\infty(\overline Q):
 v_1|_\Sigma=0,\quad v_1|_{t=0}=v_1|_{t=T}=0\right\}.
\]
By the preceding Carleman estimate, we have
\begin{equation}\label{3.11}
\begin{aligned}
 C_0\bigg(&
 \left(\frac{\delta}{h}\right)^{\!1/2}
 \|\partial_\nu v_1\|_{L^2(S_{1,-})}
 +\|\partial_\nu v_1\|_{L^2(S_{1,0})}
 +\frac1h\|v_1\|_{L^2(Q)}
 +\|\nabla v_1\|_{L^2(Q)}\bigg)
 \\
 &\leq
 \|L_1v_1\|_{L^2(Q)}
 +h^{-1/2}\|\partial_\nu v_1\|_{L^2(S_{1,+})}
\end{aligned}
\end{equation}
for every \(v_1\in\mathcal V_1\).

Consider the space
\(\mathcal Y_1:=L^2(Q)\times L^2(S_{1,+}),\)
equipped with the weighted norm
\(\|(w,w_+)\|_{\mathcal Y_1} :=\|w\|_{L^2(Q)}+h^{-1/2}\|w_+\|_{L^2(S_{1,+})}.\)
Define the subspace
\[
 X_1:=
 \left\{\left(L_1v_1,\partial_\nu v_1|_{S_{1,+}}\right):
 v_1\in\mathcal V_1\right\}\subset\mathcal Y_1.
\]
Estimate \eqref{3.11} shows that every element of \(X_1\) has a unique
representation of this form. Indeed, if
\[
  L_1v_1=0,
  \qquad
  \partial_\nu v_1|_{S_{1,+}}=0,
\]
then \eqref{3.11} implies \(v_1=0\).

For convenience, set
\[
 A_1:=h\|f_1\|_{L^2(Q)}
 +\left(\frac h\delta\right)^{\!1/2}
 \|f_{1,-}\|_{L^2(S_{1,-})}
 +\|f_{1,-}\|_{L^2(S_{1,0})}.
\]
Define \(l_1:X_1\to\mathbb C\) by
\[
 l_1\left(L_1v_1,\partial_\nu v_1|_{S_{1,+}}\right)
 :=(f_1,v_1)_{L^2(Q)}
 -(f_{1,-},\partial_\nu v_1)_{L^2(S_{1,-}\cup S_{1,0})}.
\]
It follows from \eqref{3.11} that
\begin{align*}
 \left|l_1\left(L_1v_1,\partial_\nu v_1|_{S_{1,+}}\right)\right|
 &\leq
 \|f_1\|_{L^2(Q)}\|v_1\|_{L^2(Q)}
 \\
 &\quad+
 \|f_{1,-}\|_{L^2(S_{1,-})}
 \|\partial_\nu v_1\|_{L^2(S_{1,-})}
 \\
 &\quad+
 \|f_{1,-}\|_{L^2(S_{1,0})}
 \|\partial_\nu v_1\|_{L^2(S_{1,0})}
 \\
 &\leq \frac{A_1}{C_0}
 \left(\|L_1v_1\|_{L^2(Q)}
 +h^{-1/2}\|\partial_\nu v_1\|_{L^2(S_{1,+})}\right)
 \\
 &=\frac{A_1}{C_0}
 \left\|\left(L_1v_1,
 \partial_\nu v_1|_{S_{1,+}}\right)\right\|_{\mathcal Y_1}.
\end{align*}
Thus, by the Hahn--Banach theorem, \(l_1\) extends to a continuous linear
functional
\(\overline l_1:\mathcal Y_1\longrightarrow\mathbb C\)
satisfying
\[
 \|\overline l_1\|_{\mathcal Y_1'}\leq\frac{A_1}{C_0}.
\]

The restrictions
\[
 w\longmapsto\overline l_1(w,0),
 \qquad
 w_+\longmapsto\overline l_1(0,w_+)
\]
are continuous linear functionals on \(L^2(Q)\) and \(L^2(S_{1,+})\),
respectively. Hence, by the Riesz representation theorem, there exist
\[
 u_1\in L^2(Q),
 \qquad
 u_{1,+}\in L^2(S_{1,+}),
\]
such that
\(\overline l_1(w,w_+) =(u_1,w)_{L^2(Q)}+(u_{1,+},w_+)_{L^2(S_{1,+})}\)
for every \((w,w_+)\in\mathcal Y_1\). Moreover,
\[
 \max\left\{\|u_1\|_{L^2(Q)},
 h^{1/2}\|u_{1,+}\|_{L^2(S_{1,+})}\right\}
 \leq\frac{A_1}{C_0}.
\]
In particular, this gives \eqref{3.9}.

By the definition of \(\overline l_1\), for every \(v_1\in\mathcal V_1\),
\begin{equation}\label{3.12}
\begin{aligned}
 &(u_1,L_1v_1)_{L^2(Q)}
 +(u_{1,+},\partial_\nu v_1)_{L^2(S_{1,+})}
 \\
 &\qquad=(f_1,v_1)_{L^2(Q)}
 -(f_{1,-},\partial_\nu v_1)_{L^2(S_{1,-}\cup S_{1,0})}.
\end{aligned}
\end{equation}

Taking \(v_1\in C_0^\infty(Q)\) in \eqref{3.12}, all the boundary terms
vanish, and therefore
\((u_1,L_1v_1)_{L^2(Q)}=(f_1,v_1)_{L^2(Q)}.\)
Since the distributional adjoint of \(L_1\) is
\(L_1^*=e^{-\phi/h}\mathcal L_{g,q}e^{\phi/h},\)
we obtain
\begin{align}\label{3.13}
 e^{-\phi/h}\mathcal L_{g,q}(e^{\phi/h}u_1)
 =f_1\qquad\text{in }Q.
\end{align}
Set \(U_1:=e^{\phi/h}u_1\). For each fixed \(h>0\), the exponential weight
is smooth and bounded on \(\overline Q\), and hence \(U_1\in L^2(Q)\).
Moreover, \eqref{3.13} gives
\(\mathcal L_{g,q}U_1=e^{\phi/h}f_1\in L^2(Q).\)
Since \(qU_1\in L^2(Q)\), it follows that
\((\partial_t-\Delta_g)U_1\in L^2(Q),\)
and consequently \(U_1\in\mathcal H_+\). In particular,
\(\tau_0U_1\in H^{-1/2,-1/4}(\Sigma)\)
is well defined by the trace result of Section \ref{sec2}.

We now identify this trace. Let \(v_1\in\mathcal V_1\) and set
\(W_1:=e^{-\phi/h}v_1\). Then
\[
 W_1|_\Sigma=0,
 \qquad
 W_1|_{t=0}=W_1|_{t=T}=0.
\]
The generalized Green identity, together with \eqref{3.13}, yields
\begin{align*}
 (u_1,L_1v_1)_{L^2(Q)}
 &=(f_1,v_1)_{L^2(Q)}
 \\
 &\quad-
 \left(\tau_0U_1,\partial_\nu W_1\right)_
 {H^{-1/2,-1/4}(\Sigma),\,H^{1/2,1/4}(\Sigma)}.
\end{align*}
Because \(v_1|_\Sigma=0\), we have
\[
 \partial_\nu W_1=e^{-\phi/h}\partial_\nu v_1
 \qquad\text{on }\Sigma.
\]
Substituting the preceding identity into \eqref{3.12}, we obtain
\begin{equation}\label{3.14}
\begin{aligned}
 &\left(\tau_0U_1,e^{-\phi/h}\partial_\nu v_1\right)_
 {H^{-1/2,-1/4}(\Sigma),\,H^{1/2,1/4}(\Sigma)}
 \\
 &\qquad=
 (f_{1,-},\partial_\nu v_1)_{L^2(S_{1,-}\cup S_{1,0})}
 +(u_{1,+},\partial_\nu v_1)_{L^2(S_{1,+})}.
\end{aligned}
\end{equation}

Define \(\gamma_1\in L^2(\Sigma)\) by
\[
 \gamma_1(t,x):=
 \begin{cases}
 e^{\phi(t,x)/h}f_{1,-}(t,x),
   &(t,x)\in S_{1,-}\cup S_{1,0},\\[2mm]
 e^{\phi(t,x)/h}u_{1,+}(t,x),
   &(t,x)\in S_{1,+}.
 \end{cases}
\]
We identify \(L^2(\Sigma)\) with a subspace of
\(H^{-1/2,-1/4}(\Sigma)\) through the canonical continuous embedding
\(J:L^2(\Sigma)\longrightarrow H^{-1/2,-1/4}(\Sigma)\)
defined by
\((Jg,\eta)_{H^{-1/2,-1/4}(\Sigma),\,H^{1/2,1/4}(\Sigma)} :=(g,\eta)_{L^2(\Sigma)}.\)
This embedding is continuous because
\(H^{1/2,1/4}(\Sigma)\hookrightarrow L^2(\Sigma).\)
Thus, \eqref{3.14} can be rewritten as
\[
 \left(\tau_0U_1-J\gamma_1,
 e^{-\phi/h}\partial_\nu v_1\right)_
 {H^{-1/2,-1/4}(\Sigma),\,H^{1/2,1/4}(\Sigma)}=0
\]
for every \(v_1\in\mathcal V_1\).

By the parabolic trace-extension theorem and a density argument, the set of
normal traces
\[
 \left\{\partial_\nu v_1|_\Sigma:v_1\in\mathcal V_1\right\}
\]
is dense in \(H^{1/2,1/4}(\Sigma)\). Multiplication by the smooth function
\(e^{-\phi/h}\) is an isomorphism of this space. It follows that
\[
 \tau_0U_1=J\gamma_1
 \qquad\text{in }H^{-1/2,-1/4}(\Sigma).
\]
Identifying \(J\gamma_1\) with its \(L^2(\Sigma)\) representative
\(\gamma_1\), we conclude that \(\tau_0U_1\in L^2(\Sigma)\) and
\[
 \tau_0U_1=e^{\phi/h}f_{1,-}
 \qquad\text{a.e. on }S_{1,-}\cup S_{1,0}.
\]
This proves all the assertions concerning \(u_1\). The proof for \(u_2\) is
analogous.
\end{proof}

\section{Complex geometrical optics solutions}
\label{sec4}

Throughout this section, let \((M,g)\) be product-admissible, and assume that \(\partial M_{\mathrm{tan}}\) has zero measure in \(\partial M\). This section is devoted to the construction of complex geometrical optics (CGO) solutions via the WKB method. More specifically, we will construct a family of exponentially growing solutions to
\begin{align}\label{4.1}
	\begin{cases}
		\mathcal L_{g,q}u_1(t,x)=0,\quad (t,x)\in Q\\
		\tau_0 u_1(t,x)=0,\enspace (t,x)\in\Sigma\setminus\Sigma_+
	\end{cases}
\end{align}
of the form 
\begin{align}\label{4.2}
	u_1=e^{\frac{1}{h}(\phi(t,x)+\mathrm{i}\psi_1(x))}(a_1(t,x)+r_1(t,x))
\end{align}
and a family of exponentially decaying solutions to
\begin{align}\label{4.3}
	\begin{cases}
		\mathcal L^*_{g,q}u_2(t,x)=0,\quad (t,x)\in Q\\
		\tau_0 u_2(t,x)=0,\quad (t,x)\in\Sigma\setminus\Sigma_-
	\end{cases}
\end{align}
of the form 
\begin{align}\label{4.4}
	u_2=e^{-\frac{1}{h}(\phi(t,x)+\mathrm{i}\psi_2(x))}(a_2(t,x)+r_2(t,x)).
\end{align}
Here \(\phi(t,x)=x_1+\frac{1}{h}\beta^2t\), \(\beta\in (\frac{1}{\sqrt{3}},1)\). For \(j=1,2\), \(\psi_j(x)\) is a real-valued phase, \(a_j\) is complex-valued and \(r_j\) is a remainder term small when \(h\) is small. Let \(\rho_j(t,x)=\phi(t,x)+\mathrm{i}\psi_j(x)\). We extend \(g\) complex bilinearly to the complexified tangent bundle and retain the notation
\(\lvert\zeta\rvert_g^2:=\langle\zeta,\zeta\rangle_g\)
for a complex tangent vector \(\zeta\). Notice that this is the complex-bilinear quadratic form associated with \(g\), rather than a Hermitian norm.
We first consider \eqref{4.1}. The conjugated operator \(P_{\rho_1,h}:=e^{-\frac{\rho_1}{h}}h^2\mathcal L_{g,q} e^{\frac{\rho_1}{h}}\) can be expressed as
\begin{align}
	P_{\rho_1,h}=h\partial_t\rho_1-\lvert\nabla\rho_1\rvert_{g}^2-h(2\langle\nabla\rho_1,\nabla\cdot\rangle_{g}+\Delta_{g}\rho_1)+h^2\mathcal L_{g,q}.\notag
\end{align}
If \eqref{4.2} is a solution of \eqref{4.1}, one has \(P_{\rho_1,h}(a_1+r_1)=0\). We set
\begin{align}
	\lvert\nabla\rho_1\rvert_{g}^2&=h\partial_t\rho_1,\label{4.5}
	\\(\langle2\nabla\rho_1,\nabla\cdot\rangle_{g}+\Delta_{g}\rho_1)a_1&=0,\label{4.6}
	\\P_{\rho_1,h}r_1&=-h^2\mathcal L_{g,q}a_1.\label{4.7}
\end{align}
Under the simplicity assumption on $M_0$, these equations can be solved in global polar normal coordinates. Let \((D,g_0)\) be a simple manifold such that \((M_0,g_0)\Subset(D^\circ,g_0)\). Choose \(\omega\in\partial D\) as the center and introduce polar normal
coordinates \((r,\theta)\) by
\[
 x'=\exp_\omega^D(r\theta),
 \qquad r>0,\quad \theta\in S_\omega(D),
\]
where
\[
 S_\omega(D):=
 \left\{\theta\in T_\omega D:
 |\theta|_{g_0}=1,\
 \langle\theta,\nu(\omega)\rangle_{g_0}<0\right\}.
\]
By the Gauss lemma,
\(g_0(r,\theta)=dr^2+g_1(r,\theta),\)
where \(g_1(r,\theta)\) is a smoothly \(r\)-dependent metric on \(S_\omega(D)\). Hence
\(g(x_1,r,\theta)=dx_1^2+dr^2+g_1(r,\theta).\)

The eikonal equation \eqref{4.5} is equivalent to
\(|\nabla \psi_1|^2_{g}=1-\beta^2,\enspace \langle\nabla\varphi,\nabla\psi_1\rangle_{g}=0.\)
Here \(\varphi(x)=x_1\). We may therefore take \(\psi_1(x)=\sqrt{1-\beta^2}\,\mathrm{dist}_\omega(x')\), where \(\mathrm{dist}_\omega\) denotes the Riemannian distance from \(\omega\) on \((D,g_0)\). Thus, in polar normal coordinates,
\[
 \psi_1(x)=\sqrt{1-\beta^2}\,r,
 \qquad
 \rho_1=x_1+\mathrm{i}\sqrt{1-\beta^2}\,r+\frac{\beta^2t}{h}.
\]
Next, we consider the transport equation \eqref{4.6}. In the coordinates \((x_1,r,\theta)\), this equation becomes
\begin{align*}
	(\partial_{x_1}+\mathrm{i}(\sqrt{1-\beta^2})\partial_r+\mathrm{i}(\sqrt{1-\beta^2})\frac{\partial_r b(r,\theta)}{4b(r,\theta)})a_1(t,x)=0,
\end{align*}
where \(b(r,\theta)=\det g_1(r,\theta)\).
Then we may choose \(a_1\) as the function
\begin{align}
	a_1=m_1(t)e^{\mathrm{i}\lambda(\sqrt{1-\beta^2})x_1-\lambda r}\alpha_1(\theta)b(r,\theta)^{-\frac{1}{4}}\label{4.8}
\end{align}
where \(\lambda\in\mathbb{R}\), \(\alpha_1(\theta)\in C^\infty(S_\omega(D))\) and \(m_1(t)\in C^\infty_0(0,T)\).

Finally, equation \eqref{4.7} can be written as
\(e^{-{\phi}/{h}}\mathcal L_{g,q}(e^{{\phi}/{h}}(e^{{\mathrm{i}\psi_1}/{h}}r_1))=-e^{{\mathrm{i}\psi_1}/{h}}\mathcal L_{g,q}a_1\)
In Proposition \ref{P3.4}, take
\[
 f_1=-e^{\mathrm{i}\psi_1/h}\mathcal{L}_{g,q}a_1,
 \qquad
 f_{1,-}=-e^{\mathrm{i}\psi_1/h}a_1
 \quad\text{on }S_{1,-}\cup S_{1,0}.
\]
Since \(a_1\) is independent of \(h\) and \(\psi_1\) is real-valued,
\(\lVert f_1\rVert_{L^2(Q)}=O(1)\). Moreover, if \(\sigma\) denotes the
measure on \(\Sigma\), then
\begin{align*}
 \lVert f_{1,-}\rVert_{L^2(S_{1,-})}
 &\leq C\,\sigma(\{\partial_\nu\phi\leq-\delta\})^{1/2},\\
 \lVert f_{1,-}\rVert_{L^2(S_{1,0})}
 &\leq C\bigl(\sigma(\{-\delta<\partial_\nu\phi<0\})^{1/2}
 +\sigma(\Sigma_{\mathrm{tan}})^{1/2}
 +\sigma(\{0<\partial_\nu\phi<h/3\})^{1/2}\bigr).
\end{align*}
Proposition \ref{P3.4} therefore yields a remainder \(r_1\) satisfying
\(\tau_0(e^{\mathrm{i}\psi_1/h}r_1) =-e^{\mathrm{i}\psi_1/h}a_1 \quad\text{on }S_{1,-}\cup S_{1,0}\)
and
\begin{align*}
 \lVert r_1\rVert_{L^2(Q)}
 \leq C\bigl(&h+(h/\delta)^{1/2}
 \sigma(\{\partial_\nu\phi\leq-\delta\})^{1/2}
 +\sigma(\{-\delta<\partial_\nu\phi<0\})^{1/2}\\
 &+\sigma(\Sigma_{\mathrm{tan}})^{1/2}
 +\sigma(\{0<\partial_\nu\phi<h/3\})^{1/2}\bigr).
\end{align*}
Choose \(\delta=\sqrt h\) in the construction for each \(h\). Then
\((h/\delta)^{1/2}=h^{1/4}\), the two open strips in the boundary estimate
have measure tending to zero, and \(\sigma(\Sigma_{\mathrm{tan}})=0\). Hence
\begin{equation}\label{4.9}
 \lim_{h\to0}\lVert r_1\rVert_{L^2(Q)}=0.
\end{equation}
Finally, \(\Sigma\setminus\Sigma_+\subset S_{1,-}\cup S_{1,0}\), so
\(\tau_0u_1=0\) on \(\Sigma\setminus\Sigma_+\).
Therefore, we have proved
\begin{proposition}\label{P4.1}
	Let \((D,g_0)\) be a simple manifold such that \((M_0,g_0)\Subset(D^\circ,g_0)\), let \(\omega\in\partial D\), and let \((r,\theta)\) be the polar normal coordinates centered at \(\omega\). Suppose that \(q\in L^\infty(Q)\) and \(\partial M_{\mathrm{tan}}\) has zero measure in \(\partial M\). Then the equation
	\(\mathcal{L}_{g,q}u_1=0\quad\text{in }Q\)
	has a solution \(u_1\in\mathcal H_+\) of the form
	\begin{align}\label{4.10}
		u_1=e^{(x_1+i(\sqrt{1-\beta^2})r+\frac{1}{h}\beta^2t)/h}(a_1+r_1)
	\end{align}
	where \(a_1\) satisfies \eqref{4.8}, \(\lim_{h\to0}\lVert r_1\rVert_{L^2(Q)}=0\), and \(\tau_0u_1=0\) on \(\Sigma\setminus\Sigma_+\).
\end{proposition}
Next we consider equation \eqref{4.3}. Denote the conjugated operator $P^*_{\rho_2,h}=e^{\frac{\rho_2}{h}}h^2\mathcal L^*_{g,q}e^{-\frac{\rho_2}{h}}$. Then
\(P^*_{\rho_2,h}=h\partial_t\rho_2-\lvert\nabla\rho_2\rvert_g^2+h(2\langle\nabla\rho_2,\nabla\cdot\rangle_g+\Delta_g\rho_2)+h^2\mathcal L^*_{g,q}.\)
As above, we set 
\begin{align}
	\lvert\nabla\rho_2\rvert_{g}^2&=h\partial_t \rho_2,\label{4.11}
	\\(\langle2\nabla\rho_2,\nabla\cdot\rangle_{g}+\Delta_{g}\rho_2)a_2&=0,\label{4.12}
	\\P^*_{\rho_2,h}r_2&=-h^2\mathcal L^*_{g,q}a_2.\label{4.13}
\end{align}
Notice that \eqref{4.11} and \eqref{4.12} are the same as \eqref{4.5} and \eqref{4.6}, respectively. Thus, by a similar argument, we obtain
\(\psi_2=-(\sqrt{1-\beta^2})r\)
and
\begin{align}\label{4.14}
	(\partial_{x_1}-\mathrm{i}(\sqrt{1-\beta^2})\partial_r-\mathrm{i}(\sqrt{1-\beta^2})\frac{\partial_r b(r,\theta)}{4b(r,\theta)})a_2(t,x)=0
\end{align}
in the coordinates \((x_1,r,\theta)\). Then
\begin{align}\label{4.15}
	a_2=m_2(t)e^{-\mathrm{i}\lambda(\sqrt{1-\beta^2})x_1-\lambda r}\alpha_2(\theta)b(r,\theta)^{-\frac{1}{4}}
\end{align}
will be a solution of \eqref{4.14}, where \(\lambda\in\mathbb{R}\), \(\alpha_2(\theta)\in C^\infty(S_\omega(D))\) and \(m_2(t)\in C_0^\infty(0,T)\). 

Equation \eqref{4.13} is equivalent to
\(e^{{\phi}/{h}}\mathcal L^*_{g,q}(e^{-{\phi}/{h}}(e^{-{\mathrm{i}\psi_2}/{h}}r_2))=-e^{-{\mathrm{i}\psi_2}/{h}}\mathcal L^*_{g,q}a_2\)
In Proposition \ref{P3.4}, take
\[
 f_2=-e^{-\mathrm{i}\psi_2/h}\mathcal{L}^*_{g,q}a_2,
 \qquad
 f_{2,+}=-e^{-\mathrm{i}\psi_2/h}a_2
 \quad\text{on }S_{2,+}\cup S_{2,0}.
\]
Then
\(\tau_0(e^{-\mathrm{i}\psi_2/h}r_2) =-e^{-\mathrm{i}\psi_2/h}a_2 \quad\text{on }S_{2,+}\cup S_{2,0}.\)
As in the construction of \(r_1\), Proposition \ref{P3.4} gives
\begin{align*}
 \lVert r_2\rVert_{L^2(Q)}
 \leq C\bigl(&h+(h/\delta)^{1/2}
 \sigma(\{\partial_\nu\phi\geq\delta\})^{1/2}
 +\sigma(\{0<\partial_\nu\phi<\delta\})^{1/2}\\
 &+\sigma(\Sigma_{\mathrm{tan}})^{1/2}
 +\sigma(\{-h/3<\partial_\nu\phi<0\})^{1/2}\bigr).
\end{align*}
Again choosing \(\delta=\sqrt h\) and letting \(h\to0\) gives
\(\lim_{h\to0}\lVert r_2\rVert_{L^2(Q)}=0.\)
Since \(\Sigma\setminus\Sigma_-\subset S_{2,+}\cup S_{2,0}\), we also
have \(\tau_0u_2=0\) on \(\Sigma\setminus\Sigma_-\). Therefore, we have proved
\begin{proposition}\label{P4.2}
	Let \((D,g_0)\) be a simple manifold such that \((M_0,g_0)\Subset(D^\circ,g_0)\), let \(\omega\in\partial D\), and let \((r,\theta)\) be the polar normal coordinates centered at \(\omega\). Suppose that \(q\in L^\infty(Q)\) and \(\partial M_{\mathrm{tan}}\) has zero measure in \(\partial M\). Then the equation
	\(\mathcal{L}^*_{g,q}u_2=0\quad\text{in }Q\)
	has a solution \(u_2\in\mathcal H_-\) of the form
	\begin{align}\label{4.16}
		u_2=e^{-(x_1-i(\sqrt{1-\beta^2})r+\frac{1}{h}\beta^2t)/h}(a_2+r_2)
	\end{align}
	where \(a_2\) satisfies \eqref{4.15}, \(\lim_{h\to0}\lVert r_2\rVert_{L^2(Q)}=0\), and \(\tau_0u_2=0\) on \(\Sigma\setminus\Sigma_-\).
\end{proposition}

\section{Proof of uniqueness}
\label{sec5}
Let \(u_1\in\mathcal H_+\) be the growing CGO solution associated with
\(q_1\), constructed in Section \ref{sec4}, so that
\[
 \mathcal L_{g,q_1}u_1=0\quad\text{in }Q,
 \qquad
 \tau_0u_1=0\quad\text{on }\Sigma\setminus\Sigma_+.
\]
In particular, \(\tau_0u_1\in L^2(\Sigma)\) and hence
\(\tau_0u_1\in\mathcal D_+\). Use
\[
 u_0=r_0u_1,
 \qquad
 f=\tau_0u_1
\]
as the input data for the equation with potential \(q_2\), and let
\(v\in\mathcal H_+\) be the corresponding transposition solution:
\[
 \mathcal L_{g,q_2}v=0\quad\text{in }Q,
 \qquad
 r_0v=r_0u_1,
 \qquad
 \tau_0v=\tau_0u_1.
\]
The equality
\(\Lambda_{q_1}^{\Sigma_+,\Sigma_-} =\Lambda_{q_2}^{\Sigma_+,\Sigma_-}\)
implies
\[
 r_Tv=r_Tu_1,
 \qquad
 \tau_1v|_{\Sigma_-}=\tau_1u_1|_{\Sigma_-}.
\]

Set \(w=u_1-v\) and \(q=q_2-q_1\). Then
\[
 \mathcal L_{g,q_2}w=qu_1\quad\text{in }Q,
 \qquad
 r_0w=r_Tw=0,
 \qquad
 \tau_0w=0,
 \qquad
 \tau_1w|_{\Sigma_-}=0.
\]
Since \(qu_1\in L^2(Q)\), the standard \(L^2\) parabolic regularity for
the problem with homogeneous Dirichlet and initial data, together with
uniqueness of transposition solutions, gives
\(w\in H^{2,1}(Q).\)
Consequently,
\[
 \tau_1w\in H^{1/2,1/4}(\Sigma),
 \qquad
 r_0w,r_Tw\in H_0^1(M).
\]

Let \(u_2\in\mathcal H_-\) be the decaying CGO solution associated with
\(q_2\), satisfying
\[
 \mathcal L^*_{g,q_2}u_2=0\quad\text{in }Q,
 \qquad
 \tau_0u_2\in L^2(\Sigma),
 \qquad
 \tau_0u_2=0\quad\text{on }\Sigma\setminus\Sigma_-.
\]
The generalized Green identity for
\(w\in H^{2,1}(Q)\) and \(u_2\in\mathcal H_-\) reads
\begin{align*}
&\int_Q(\mathcal L_{g,q_2}w)\overline{u_2}\,dV_gdt
 -\int_Qw\,\overline{\mathcal L^*_{g,q_2}u_2}\,dV_gdt
 \\
&\quad=
 (r_Tu_2,r_Tw)_{H^{-1}(M),H_0^1(M)}
 -(r_0u_2,r_0w)_{H^{-1}(M),H_0^1(M)}
 \\
&\qquad
 +(\tau_1u_2,\tau_0w)_{
 H^{-3/2,-3/4}(\Sigma),\,H_0^{3/2,3/4}(\Sigma)}
 \\
&\qquad
 -(\tau_0u_2,\tau_1w)_{
 H^{-1/2,-1/4}(\Sigma),\,H^{1/2,1/4}(\Sigma)}.
\end{align*}
The first three terms on the right-hand side vanish by the boundary and
time-trace conditions for \(w\). For the last term, both factors have \(L^2\)
representatives, and hence
\((\tau_0u_2,\tau_1w)_{ H^{-1/2,-1/4}(\Sigma),\,H^{1/2,1/4}(\Sigma)} =(\tau_0u_2,\tau_1w)_{L^2(\Sigma)}=0.\)
Indeed, \(\tau_1w=0\) on \(\Sigma_-\), whereas
\(\tau_0u_2=0\) on \(\Sigma\setminus\Sigma_-\). Using the equations for
\(w\) and \(u_2\) in the preceding Green identity, we therefore obtain
\begin{equation}\label{5.1}
 \int_0^T\int_M q(t,x)u_1(t,x)\overline{u_2(t,x)}
 \,dV_gdt=0,
 \qquad q=q_2-q_1.
\end{equation}
We recall the injectivity result for the attenuated geodesic ray transform
that will be used below. Let \(SD\) be the unit sphere bundle of \((D,g_0)\)
and let
\(\partial_+SD=\{(x,\xi)\in SD:x\in\partial D, \ \langle\xi,\nu(x)\rangle_{g_0}<0\}.\)
For \((x,\xi)\in\partial_+SD\), denote by
\(\gamma_{x,\xi}:[0,\tau(x,\xi)]\to D\) the corresponding maximal
unit-speed geodesic. For a real-valued attenuation \(a\), define
\begin{equation}\label{5.2}
 I_aF(x,\xi)
 :=\int_0^{\tau(x,\xi)}F(\gamma_{x,\xi}(s))
 \exp\!\left(\int_0^s a(\gamma_{x,\xi}(\ell))\,d\ell\right)ds.
\end{equation}

\begin{lemma}\label{L5.1}
Let \((D,g_0)\) be a compact simple manifold with smooth boundary. There exists \(\varepsilon_0>0\) such that, for every real-valued \(a\in C^\infty(D)\) satisfying \(\|a\|_{L^\infty(D)}\leq\varepsilon_0\), the attenuated geodesic ray transform \(I_a\) is injective on \(C(D;\mathbb C)\).
\end{lemma}

The assertion follows from \cite[Theorem~7.1]{FerreriaKenigSalo2009}.

We now insert the CGO solutions \eqref{4.10} and \eqref{4.16} into
\eqref{5.1}. Their exponential factors cancel and, therefore
\[
 0=\int_Qq(a_1+r_1)\overline{(a_2+r_2)}\,dV_gdt.
\]
The amplitudes \(a_1,a_2\) are bounded independently of \(h\). Moreover,
\begin{align*}
 \left|\int_Qqa_1\overline{r_2}\,dV_gdt\right|
 &\leq\lVert qa_1\rVert_{L^2(Q)}\lVert r_2\rVert_{L^2(Q)},\\
 \left|\int_Qqr_1\overline{a_2}\,dV_gdt\right|
 &\leq\lVert qa_2\rVert_{L^2(Q)}\lVert r_1\rVert_{L^2(Q)},\\
 \left|\int_Qqr_1\overline{r_2}\,dV_gdt\right|
 &\leq\lVert q\rVert_{L^\infty(Q)}
 \lVert r_1\rVert_{L^2(Q)}\lVert r_2\rVert_{L^2(Q)}.
\end{align*}
Consequently, letting \(h\to0\) gives
\begin{equation}\label{5.3}
 \int_0^T\int_Mq(t,x)a_1(t,x)\overline{a_2(t,x)}\,dV_gdt=0.
\end{equation}

Set \(\alpha=\sqrt{1-\beta^2}\). Since the metric is product-admissible,
\(dV_g=dx_1dV_{g_0}\), and in the polar normal coordinates of Section
\ref{sec4},
\(dV_{g_0}=b(r,\theta)^{1/2}drd\theta\). Define, for \(x\in M\),
\[
 P(x_1,x'):=\int_0^Tq(t,x_1,x')m_1(t)\overline{m_2(t)}\,dt,
\]
and extend \(P\) by zero from \(M\) to \(\mathbb R\times D\). Since
\(q=q_2-q_1=0\) on \(\Sigma\), this zero extension is continuous and
compactly supported in \(\mathbb R\times D\). Substitution of \eqref{4.8} and \eqref{4.15}
into \eqref{5.3} yields
\begin{align}\label{5.4}
 \int_{S_\omega(D)}\alpha_1(\theta)\overline{\alpha_2(\theta)}
 \int_0^{\tau(\omega,\theta)}e^{-2\lambda r}
 \left(\int_{\mathbb R}e^{2\mathrm{i}\alpha\lambda x_1}
 P(x_1,r,\theta)\,dx_1\right)drd\theta=0.
\end{align}
Since the preceding CGO construction can be carried out for every \(\omega\in\partial D\), identity \eqref{5.4} holds for every incoming boundary point and direction. Because \(\alpha_1\) and \(\alpha_2\) are arbitrary smooth functions on \(S_\omega(D)\), we may first take \(\alpha_2=1\) and then vary \(\alpha_1\). It follows that
\[
 \int_0^{\tau(\omega,\theta)}e^{-2\lambda r}
 \left(\int_{\mathbb R}e^{2\mathrm{i}\alpha\lambda x_1}
 P(x_1,\gamma_{\omega,\theta}(r))\,dx_1\right)dr=0
\]
for every \((\omega,\theta)\in\partial_+SD\).

Introduce the partial Fourier transform
\[
 \widehat P(\xi,x'):=\int_{\mathbb R}e^{-\mathrm{i}\xi x_1}
 P(x_1,x')\,dx_1
\]
and set \(F_\lambda(x')=\widehat P(-2\alpha\lambda,x')\). The preceding
identity can be written as
\begin{equation}\label{5.5}
 I_{-2\lambda}F_\lambda=0\quad\text{on }\partial_+SD.
\end{equation}
For sufficiently small \(|\lambda|\), Lemma \ref{L5.1} applies and gives
\[
 \widehat P(-2\alpha\lambda,x')=0,
 \qquad x'\in D.
\]
For every fixed \(x'\), the function \(P(\cdot,x')\) is compactly
supported. Hence \(\widehat P(\cdot,x')\) is entire in the Fourier variable.
Since it vanishes on an open interval, analytic continuation gives
\(\widehat P(\xi,x')=0\) for every \(\xi\in\mathbb R\). Thus \(P=0\), that is,
\[
 \int_0^Tq(t,x)m_1(t)\overline{m_2(t)}\,dt=0,
 \qquad x\in M.
\]
Finally, let \(m_1\in C_0^\infty(0,T)\) be arbitrary and choose
\(m_2\in C_0^\infty(0,T)\) equal to one on \(\operatorname{supp}(m_1)\).
Then
\[
 \int_0^Tq(t,x)m_1(t)\,dt=0.
\]
It follows that \(q=0\) in \(Q\). Since \(q=q_2-q_1\), we conclude that
\(q_1=q_2\) in \(Q\), which proves Theorem \ref{T1.2}.

\begin{appendices}
\section{The conformal reduction}\label{app:conformal}

In this appendix, we formulate the analogue of Theorem \ref{T1.2} for a
general admissible metric. Let
\[
 g=c\,\widetilde g,
 \qquad
 \widetilde g=dx_1^2\oplus g_0,
\]
where \(c\in C^\infty(M)\) is strictly positive. For such a metric, the
parabolic operator compatible with the conformal reduction is
\[
 \mathcal L^{(c)}_{g,q}
 :=c^{-1}\partial_t-\Delta_g+q,
 \qquad
 \bigl(\mathcal L^{(c)}_{g,q}\bigr)^*
 :=-c^{-1}\partial_t-\Delta_g+\overline q.
\]
When \(c\equiv1\), these operators coincide with
\(\mathcal L_{g,q}\) and \(\mathcal L^*_{g,q}\), respectively.

Consider the initial-boundary value problem
\begin{equation}\label{A.1}
\left\{
\begin{aligned}
 \mathcal L^{(c)}_{g,q}u&=0
 &&\text{in }Q,\\
 u&=f
 &&\text{on }\Sigma,\\
 u|_{t=0}&=u_0
 &&\text{in }M.
\end{aligned}
\right.
\end{equation}
Set
\[
 \alpha:=\frac{n-2}{4},
 \qquad
 v:=c^\alpha u.
\]
The conformal transformation formula for the Laplace--Beltrami operator is
\[
 \Delta_g w
 =c^{-1}\left(
 \Delta_{\widetilde g}w
 +\frac{n-2}{2}c^{-1}
 \langle\nabla c,\nabla w\rangle_{\widetilde g}
 \right).
\]
Consequently,
\begin{equation}\label{A.2}
 c^{\frac{n+2}{4}}
 \mathcal L^{(c)}_{g,q}
 \left(c^{-\frac{n-2}{4}}v\right)
 =
 \left(\partial_t-\Delta_{\widetilde g}+\widetilde q\right)v,
\end{equation}
where
\begin{equation}\label{A.3}
 \widetilde q
 :=cq+q_c,
 \qquad
 q_c:=
 c^{-\frac{n-2}{4}}
 \Delta_{\widetilde g}
 \left(c^{\frac{n-2}{4}}\right).
\end{equation}
Since \(c\) is independent of \(t\), the corresponding identity for the
formal adjoint is
\begin{equation}\label{A.4}
 c^{\frac{n+2}{4}}
 \bigl(\mathcal L^{(c)}_{g,q}\bigr)^*
 \left(c^{-\frac{n-2}{4}}v\right)
 =
 \left(-\partial_t-\Delta_{\widetilde g}
 +\overline{\widetilde q}\right)v.
\end{equation}
Thus \eqref{A.1} is equivalent to
\begin{equation}\label{A.5}
\left\{
\begin{aligned}
 \mathcal L_{\widetilde g,\widetilde q}v&=0
 &&\text{in }Q,\\
 v&=c^\alpha f
 &&\text{on }\Sigma,\\
 v|_{t=0}&=c^\alpha u_0
 &&\text{in }M.
\end{aligned}
\right.
\end{equation}

We next record how the boundary measurements transform. Let
\(\nu_g\) and \(\nu_{\widetilde g}\) denote the outward unit normals with
respect to \(g\) and \(\widetilde g\), respectively. Since
\[
 \nu_g=c^{-1/2}\nu_{\widetilde g},
 \qquad
 \partial_{\nu_g}x_1
 =c^{-1/2}\partial_{\nu_{\widetilde g}}x_1,
\]
the sets \(\partial M_\pm\) and \(\partial M_{\mathrm{tan}}\) are unchanged
by the conformal reduction. Moreover,
\begin{equation}\label{A.6}
 \partial_{\nu_{\widetilde g}}v
 =
 c^{n/4}\partial_{\nu_g}u
 +\alpha c^{\alpha-1}
 \bigl(\partial_{\nu_{\widetilde g}}c\bigr)u
 \qquad\text{on }\Sigma.
\end{equation}
Multiplication by a fixed smooth positive function is an isomorphism on all
the trace spaces used in this paper. In particular, it preserves the
condition that the Dirichlet data vanish on \(\Sigma_-\).

Let
\[
 \Lambda_{c,q}^{\Sigma_+,\Sigma_-}(u_0,f)
 :=
 \left(r_Tu,\partial_{\nu_g}u|_{\Sigma_-}\right)
\]
be the partial input-output map associated with \eqref{A.1}, and let
\(\widetilde\Lambda_{\widetilde q}^{\Sigma_+,\Sigma_-}\) denote the map
associated with the product-metric problem \eqref{A.5}. Equations
\eqref{A.5} and \eqref{A.6} give
\begin{align}\label{A.7}
 &\widetilde\Lambda_{\widetilde q}^{\Sigma_+,\Sigma_-}
 \left(c^\alpha u_0,c^\alpha f\right)\notag\\
 &\qquad=
 \left(
 c^\alpha r_Tu,\,
 \left.
 \left[
 c^{n/4}\partial_{\nu_g}u
 +\alpha c^{\alpha-1}
 \bigl(\partial_{\nu_{\widetilde g}}c\bigr)f
 \right]\right|_{\Sigma_-}
 \right).
\end{align}
It follows that, for a fixed known conformal factor \(c\),
\begin{equation}\label{A.8}
 \Lambda_{c,q_1}^{\Sigma_+,\Sigma_-}
 =
 \Lambda_{c,q_2}^{\Sigma_+,\Sigma_-}
 \quad\Longleftrightarrow\quad
 \widetilde\Lambda_{\widetilde q_1}^{\Sigma_+,\Sigma_-}
 =
 \widetilde\Lambda_{\widetilde q_2}^{\Sigma_+,\Sigma_-},
\end{equation}
where
\[
 \widetilde q_j=cq_j+q_c,\qquad j=1,2.
\]
The equivalence also proves the well-posedness and boundedness of
\(\Lambda_{c,q}^{\Sigma_+,\Sigma_-}\) from the corresponding properties in
the product case.

\begin{theorem}[General admissible case]\label{T1.2prime}
 Let \((M,g)\) be an admissible manifold of dimension \(n\geq3\), with
 \(g=c(dx_1^2\oplus g_0)\), where the strictly positive conformal factor
 \(c\in C^\infty(M)\) is known. Let \(q_j\in C(\overline Q)\),
 \(j=1,2\), and let
 \(\Lambda_{c,q_j}^{\Sigma_+,\Sigma_-}\) be the partial input-output maps
 associated with \eqref{A.1}. Assume that
 \(\partial M_{\mathrm{tan}}\) has zero measure in \(\partial M\) and that
 \(q_1=q_2\) on \(\Sigma\). Then
 \(\Lambda_{c,q_1}^{\Sigma_+,\Sigma_-} = \Lambda_{c,q_2}^{\Sigma_+,\Sigma_-}\)
 implies that \(q_1=q_2\) in \(Q\).
\end{theorem}

\begin{proof}
 For \(j=1,2\), define
 \(\widetilde q_j=cq_j+q_c.\)
 Since \(q_1=q_2\) on \(\Sigma\), we have
 \(\widetilde q_1=\widetilde q_2\) on \(\Sigma\). By \eqref{A.8}, equality
 of the maps for the conformal metric implies
 \(\widetilde\Lambda_{\widetilde q_1}^{\Sigma_+,\Sigma_-} = \widetilde\Lambda_{\widetilde q_2}^{\Sigma_+,\Sigma_-}.\)
 Theorem \ref{T1.2}, applied to the product-admissible manifold
 \((M,\widetilde g)\), gives
 \(\widetilde q_1=\widetilde q_2\) in \(Q\). In view of \eqref{A.3},
 \(0=\widetilde q_1-\widetilde q_2=c(q_1-q_2).\)
 Since \(c>0\) on \(M\), it follows that \(q_1=q_2\) in \(Q\).
\end{proof}
\end{appendices}

\section*{Acknowledgements}
During the preparation of this work, the author used OpenAI Codex (GPT-6) to revise the English, format the manuscript in LaTeX, check parts of the proof, and clarify the choice of parameter in the remainder estimates. After using this tool, the author reviewed and edited the content as needed and takes full responsibility for the content of the publication.

\section*{Statements and Declarations}

\paragraph*{Funding}
The author received no financial support for the research, authorship, or publication of this article.

\paragraph*{Competing interests}
The author declares no competing interests.

\paragraph*{Data availability}
Data sharing is not applicable to this article, as no datasets were generated or analyzed during the current study.

\paragraph*{Author contributions}
Yujian Zheng formulated the research problem, carried out the mathematical analysis, and wrote and revised the manuscript.


\begin{thebibliography}{99}
\bibitem{Ben2015} A\"icha IB. Stability estimate for a hyperbolic inverse problem with time-dependent coefficient. Inverse Problems 2015; 31 (12): 125010. \url{https://doi.org/10.1088/0266-5611/31/12/125010}

\bibitem{AvdoninSeidman1995} Avdonin S, Seidman TI. Identification of {$q(x)$} in {$u_t=\Delta u-qu$} from boundary observations. SIAM Journal on Control and Optimization 1995; 33 (4): 1247--1255. \url{https://doi.org/10.1137/S0363012993249729}

\bibitem{Belishev2007} Belishev MI. Recent progress in the boundary control method. Inverse Problems 2007; 23 (5): R1--R67. \url{https://doi.org/10.1088/0266-5611/23/5/R01}

\bibitem{BellassouedFerreira2010} Bellassoued M, Ferreira DDS. Stable determination of coefficients in the dynamical anisotropic {S}chr\"odinger equation from the {D}irichlet-to-{N}eumann map. Inverse Problems 2010; 26 (12): 125010. \url{https://doi.org/10.1088/0266-5611/26/12/125010}

\bibitem{BellassouedKianSoccorsi2018} Bellassoued M, Kian Y, Soccorsi E. An inverse problem for the magnetic {S}chr\"odinger equation in infinite cylindrical domains. Publications of the Research Institute for Mathematical Sciences 2018; 54 (4): 679--728. \url{https://doi.org/10.4171/PRIMS/54-4-1}

\bibitem{BellassouedRassas2020} Bellassoued M, Rassas I. Stability estimate for an inverse problem of the convection-diffusion equation. Journal of Inverse and Ill-Posed Problems 2020; 28 (1): 71--92. \url{https://doi.org/10.1515/jiip-2018-0072}

\bibitem{ChengYamamoto2002} Cheng J, Yamamoto M. Identification of convection term in a parabolic equation with a single measurement. Nonlinear Analysis. Theory, Methods \& Applications. An International Multidisciplinary Journal 2002; 50 (2): 163--171. \url{https://doi.org/10.1016/S0362-546X(01)00742-8}

\bibitem{ChoulliKian2013} Choulli M, Kian Y. Stability of the determination of a time-dependent coefficient in parabolic equations. Mathematical Control and Related Fields 2013; 3 (2): 143--160. \url{https://doi.org/10.3934/mcrf.2013.3.143}

\bibitem{ChoulliKian2018} Choulli M, Kian Y. Logarithmic stability in determining the time-dependent zero order coefficient in a parabolic equation from a partial {D}irichlet-to-{N}eumann map. {A}pplication to the determination of a nonlinear term. Journal de Math\'ematiques Pures et Appliqu\'ees. Neuvi\`eme S\'erie 2018; 114: 235--261. \url{https://doi.org/10.1016/j.matpur.2017.12.003}

\bibitem{DengYuYang2008} Deng ZC, Yu JN, Yang L. Identifying the coefficient of first-order in parabolic equation from final measurement data. Mathematics and Computers in Simulation 2008; 77 (4): 421--435. \url{https://doi.org/10.1016/j.matcom.2008.01.002}

\bibitem{FerreriaKenigSalo2009} Dos Santos Ferreira D, Kenig CE, Salo M, Uhlmann G. Limiting {C}arleman weights and anisotropic inverse problems. Inventiones Mathematicae 2009; 178 (1): 119--171. \url{https://doi.org/10.1007/s00222-009-0196-4}

\bibitem{FerreiraKurylevLassasSalo2016} Dos Santos Ferreira D, Kurylev Y, Lassas M, Salo M. The {C}alder\'on problem in transversally anisotropic geometries. Journal of the European Mathematical Society (JEMS) 2016; 18 (11): 2579--2626. \url{https://doi.org/10.4171/JEMS/649}

\bibitem{Eskin2008} Eskin G. Inverse problems for the {S}chr\"odinger equations with time-dependent electromagnetic potentials and the {A}haronov-{B}ohm effect. Journal of Mathematical Physics 2008; 49 (2): 022105. \url{https://doi.org/10.1063/1.2841329}

\bibitem{Eskin2017} Eskin G. Inverse problems for general second order hyperbolic equations with time-dependent coefficients. Bulletin of Mathematical Sciences 2017; 7 (2): 247--307. \url{https://doi.org/10.1007/s13373-017-0100-2}

\bibitem{FanDuan2021} Fan J, Duan Z. Determining a potential of the parabolic equation from partial boundary measurements. Inverse Problems 2021; 37 (9): 095001. \url{https://doi.org/10.1088/1361-6420/ac156d}

\bibitem{FeizmohammadiKianUhlmann2022} Feizmohammadi A, Kian Y, Uhlmann G. An inverse problem for a quasilinear convection-diffusion equation. Nonlinear Analysis. Theory, Methods \& Applications. An International Multidisciplinary Journal 2022; 222: 112921. \url{https://doi.org/10.1016/j.na.2022.112921}

\bibitem{Isakov1991} Isakov V. Completeness of products of solutions and some inverse problems for {PDE}. Journal of Differential Equations 1991; 92 (2): 305--316. \url{https://doi.org/10.1016/0022-0396(91)90051-A}

\bibitem{Kenigsalo2013} Kenig C, Salo M. The {C}alder\'on problem with partial data on manifolds and applications. Analysis \& PDE 2013; 6 (8): 2003--2048. \url{https://doi.org/10.2140/apde.2013.6.2003}

\bibitem{Kian2016} Kian Y. Stability in the determination of a time-dependent coefficient for wave equations from partial data. Journal of Mathematical Analysis and Applications 2016; 436 (1): 408--428. \url{https://doi.org/10.1016/j.jmaa.2015.12.018}

\bibitem{KianSoccorsi2019} Kian Y, Soccorsi E. H\"older stably determining the time-dependent electromagnetic potential of the {S}chr\"odinger equation. SIAM Journal on Mathematical Analysis 2019; 51 (2): 627--647. \url{https://doi.org/10.1137/18M1197308}

\bibitem{LionsMagenes1972} Lions JL, Magenes E. Non-homogeneous boundary value problems and applications. {V}ol. {II}. New York--Heidelberg: Springer-Verlag, 1972.

\bibitem{MishraPurohitVashisth2025} Mishra RK, Purohit A, Vashisth M. Inverse problem for a time-dependent convection-diffusion equation in admissible geometries. Research in the Mathematical Sciences 2025; 12 (4): 75. \url{https://doi.org/10.1007/s40687-025-00556-0}

\bibitem{SahooVashisth2020} Sahoo SK, Vashisth M. A partial data inverse problem for the convection-diffusion equation. Inverse Problems and Imaging 2020; 14 (1): 53--75. \url{https://doi.org/10.3934/ipi.2019063}

\bibitem{Ricardo2013} Salazar R. Determination of time-dependent coefficients for a hyperbolic inverse problem. Inverse Problems 2013; 29 (9): 095015. \url{https://doi.org/10.1088/0266-5611/29/9/095015}

\bibitem{SylvesterUhlmann1987} Sylvester J, Uhlmann G. A global uniqueness theorem for an inverse boundary value problem. Annals of Mathematics. Second Series 1987; 125 (1): 153--169. \url{https://doi.org/10.2307/1971291}

\bibitem{Zworski2012} Zworski M. Semiclassical analysis. Providence, RI: American Mathematical Society, 2012. \url{https://doi.org/10.1090/gsm/138}
\end{thebibliography}
\end{document}